\documentclass[11pt,letterpaper]{article}
\usepackage[letterpaper,textwidth=6.23in,textheight=9in,centering,headheight=14pt,headsep=19pt,footskip=30pt]{geometry}
\usepackage[T1]{fontenc}
\usepackage{lmodern,amsmath,amssymb,amsthm,mathtools}
\usepackage{microtype,fancyhdr,xcolor}
\usepackage{tikz}
\usepackage{array,booktabs}
\definecolor{link}{rgb}{0.09,0.23,0.41}
\usepackage[unicode,colorlinks,allcolors=link,bookmarksnumbered,
 pdftitle={The optimal rate in the high-dimensional central limit theorem for rectangles},
 pdfauthor={Hengzhi He and Guang Cheng}]{hyperref}
\usepackage{bookmark}
\newtheorem{theorem}{Theorem}[section]
\newtheorem{lemma}[theorem]{Lemma}
\newtheorem{proposition}[theorem]{Proposition}
\newtheorem{corollary}[theorem]{Corollary}
\theoremstyle{definition}
\newtheorem{example}[theorem]{Example}
\numberwithin{equation}{section}
\newcommand{\R}{\mathbb R}
\newcommand{\E}{\mathbb E}
\newcommand{\Prb}{\mathbb P}
\newcommand{\Id}{\mathrm{Id}}
\newcommand{\Var}{\operatorname{Var}}
\newcommand{\Cov}{\operatorname{Cov}}
\newcommand{\diag}{\operatorname{diag}}
\newcommand{\tr}{\operatorname{tr}}
\newcommand{\one}{\mathbf 1}
\newcommand{\ip}[1]{\big\langle #1\big\rangle}
\newcommand{\nm}[1]{\lVert #1\rVert}
\newcommand{\cI}{\mathcal I}
\newcommand{\cK}{\mathcal K}
\newcommand{\cJ}{\mathcal J}
\newcommand{\dS}{\Delta_{\Sigma}}
\newcommand{\Rect}{\mathcal R}
\newcommand{\dist}{d_{\Rect}}
\newcommand{\pp}{\mathbf p}

\newcommand{\arx}[1]{\href{https://arxiv.org/abs/#1}{\mbox{arXiv:#1}}}
\newcommand{\step}[1]{\par\smallskip\noindent\emph{#1.}\enspace}
\allowdisplaybreaks[1]
\begin{document}
\thispagestyle{plain}
\begin{center}
{\LARGE\bfseries The optimal rate in the high-dimensional\\[4pt]
central limit theorem for rectangles\par}
\vspace{14pt}
{\large Hengzhi He \qquad Guang Cheng\par}
\vspace{4pt}
{\small Department of Statistics and Data Science, UCLA\par}
\end{center}
\vspace{2pt}
\begin{abstract}
Let $W$ be a sum of independent centered random vectors in $\R^p$,
each bounded by $\delta$ in the maximum norm. Suppose every coordinate
of $W$ has variance one, and let $Z$ be a centered Gaussian vector
with the same covariance. We prove that the probabilities of any
axis-aligned rectangle under $W$ and $Z$ differ by at most
$C\delta\,\E\nm Z_\infty\log(ep)$. The bound holds for every
correlation matrix and matches the lower bounds of Chernozhukov,
Chetverikov, Kato and Koike across the full range of Gaussian
widths. The key step is an
implicit entropy correction to a smooth rectangle indicator.
It produces a term of fixed sign that absorbs the singular part
of the Taylor error before integration in time. We also obtain
the sharp rate under a finite moment bound on the maximum norm
and a relative error bound for rare exits from rectangles.
\end{abstract}

\section{Introduction}\label{sec:intro}

How many means can we approximate by a Gaussian vector at the same time?
For a single mean of bounded, standardized observations, the
Berry--Esseen theorem gives an error of order $n^{-1/2}$. Now
prescribe an interval for each of $p$ sample means. What is the
probability that all $p$ means fall in their respective intervals?
The answer depends on how the coordinates are related. At one
extreme the $p$ conditions may concern a single random variable.
At the other, a small error in each of $p$ independent tails can
change the joint probability appreciably.

Let $\Rect_p$ be the class of all products of intervals in $\R^p$,
allowing infinite endpoints and any choice of open or closed ends. Write
\[
 \dist(W,Z)=\sup_{A\in\Rect_p}
       \big|\Prb\{W\in A\}-\Prb\{Z\in A\}\big|.
\]
We also use $\dist$ for the distance between laws. Throughout, $C$ and
$c$ denote positive absolute constants whose values may change.

\begin{theorem}[Gaussian approximation over rectangles]\label{thm:main}
Let $X_1,\ldots,X_n$ be independent centered random vectors in $\R^p$.
Suppose $\nm{X_i}_\infty\le\delta$ almost surely for each $i$. Set
\[
 W=\sum_{i=1}^n X_i,\qquad \Sigma=\Cov(W),\qquad Z\sim N(0,\Sigma).
\]
If $\Sigma_{jj}=1$ for every $j$, then, with $g_\Sigma=\E\nm Z_\infty$
and $L=\log(ep)$,
\begin{equation}\label{target}
 \dist(W,Z)\le C\min\{1,\delta\,g_\Sigma L\}.
\end{equation}
The same constant works for all $n,p$ and all correlation matrices $\Sigma$.
\end{theorem}

To interpret $g_\Sigma$, write $\Sigma=UU^\top$ and let $u_j^\top$
be row $j$ of $U$. Then $g_\Sigma=\E\max_{j}|u_j^\top G|$ for a
standard Gaussian $G$. This is the Gaussian width of $\{\pm u_j:j\le p\}$. It satisfies
\begin{equation}\label{width}
 \sqrt{2/\pi}\le g_\Sigma\le\sqrt{2\log(2p)}.
\end{equation}
The lower bound uses just one coordinate. For the upper bound, apply
Jensen's inequality to $\exp(\lambda\nm Z_\infty)$, bound its expectation by
$2p\exp(\lambda^2/2)$, and optimize over $\lambda>0$.

To read \eqref{target} in the usual normalization, take
$X_i=\xi_i/\sqrt n$ with $\nm{\xi_i}_\infty\le B$.
Then \eqref{target} and \eqref{width} give
\begin{equation}\label{normalized}
 \dist(W,Z)\le C\frac{B g_\Sigma L}{\sqrt n}\le C\frac{B L^{3/2}}{\sqrt n}.
\end{equation}
For fixed $B$, the right side of \eqref{normalized} vanishes when $\log p=o(n^{1/3})$.
If $g_\Sigma$ stays bounded, $\log p=o(\sqrt n)$ suffices.

\begin{example}[Many measurements of a common signal]\label{ex:width}
Let $G_0,G_1,\ldots,G_p$ be independent standard normal random variables
and let $Z_j=\sqrt{1-\eta^2}\,G_0+\eta G_j$, where $0\le\eta\le1$.
Then
\[
 g_\Sigma\le \sqrt{2/\pi}+\eta\sqrt{2\log(2p)}.
\]
In particular, take $\eta=L^{-1/2}$. The smallest eigenvalue for $p\ge2$
and the gap between the off-diagonal correlations and one are both
$1/L$. Yet the first bound in \eqref{normalized} is $O(BL/\sqrt n)$.
Replacing $G_0,\ldots,G_p$ by independent random signs gives
observations with the same covariance and maximum norm at most
$\sqrt{1-\eta^2}+\eta\le\sqrt2$.
\end{example}

\subsection{The rate and its sharpness}\label{sec:sharp}
Chernozhukov, Chetverikov, Kato and Koike (henceforth CCKK)
\cite[Theorem~1, equation~(4)]{CCKK} proved the bound
\begin{equation}\label{old}
 C\delta g_\Sigma L\sqrt{1+\log_+\!\big(1/(\delta\sqrt L)\big)},
 \qquad \log_+x=\max\{0,\log x\}.
\end{equation}
In \cite[Supplement, Proposition~G.1, p.~S2]{CCKK}, the quantity
under the square root is capped at $L$, up to an absolute factor.
They obtained \eqref{target} under an additional fourth-moment condition
or a fixed gap from perfect absolute correlation between distinct
coordinates. Theorem~\ref{thm:main} removes the extra factor for every correlation matrix,
as proposed in \cite[Conjecture~1]{CCKK}. For $p\asymp n^\alpha$ with fixed $\alpha>0$
and fixed $B$, for instance, the worst-case bound improves from
$O(n^{-1/2}\log^2 n)$ to $O(n^{-1/2}\log^{3/2}n)$.

\step{Sharpness at a given width}
For integers $1\le k\le \ell$ with $\ell\to\infty$, set $p=k\ell$ and
$w_k=\E\max_{j\le k}|G_j|\asymp\sqrt{\log(ek)}$, using independent
standard normals. Let $B\ge2$ be allowed to vary with $n$. Whenever
$Bw_kL/\sqrt n\to0$, CCKK \cite[Theorem~4]{CCKK} construct i.i.d.\
centrally symmetric $\xi_i$ with unit marginal variances and
$\nm{\xi_i}_\infty\le B$ such that
\[
 g_\Sigma=(1+o(1))w_k,\qquad
 \dist(W,Z)\ge c\,\frac{B g_\Sigma L}{\sqrt n}.
\]
Taking $k=1$ or $k=\ell$ gives the two extremes in \eqref{width} up to
constants. Independent skewed coordinates already give the lower bound
at the large-width end \cite[Theorem~3]{CCKK}.

The case $k=1$ is instructive. The width tends to $\sqrt{2/\pi}$, yet
the factor $L$ is necessary. If all coordinates coincide exactly, the
width equals $\sqrt{2/\pi}$ and every rectangle reduces to an interval.
The scalar Berry--Esseen theorem \cite{Berry,Esseen} then bounds the
error by $CB/\sqrt n$, since $\sum_i\E|X_{i1}|^3\le B/\sqrt n$.
Thus two sequences of covariances can have the same limiting width
and different rates. The lower bounds describe the worst case at
a given width.

\subsection{The sharp rate under a moment bound}\label{sec:tailsintro}
One can also let the distribution of the summands determine the
truncation level. For $u>0$, put
\[
 v(u)=\sum_{i=1}^n \E\big[\nm{X_i}_\infty^2
                         \one_{\{\nm{X_i}_\infty>u\}}\big].
\]
\begin{corollary}[Tail second moments]\label{cor:tail}
Keep the hypotheses of Theorem~\ref{thm:main} except for boundedness.
Then
\begin{equation}\label{tail}
 \dist(W,Z)\le C\min\left\{1,\ g_\Sigma
       \inf_{u>0}\left(uL+\frac{v(u)}{u}\right)\right\}.
\end{equation}
In particular, for $q>2$ and $M_q=(\sum_i\E\nm{X_i}_\infty^q)^{1/q}<\infty$,
\begin{equation}\label{moment}
 \dist(W,Z)\le C\min\{1,\ g_\Sigma M_q L^{1-1/q}\}.
\end{equation}
\end{corollary}

To pass from \eqref{tail} to \eqref{moment}, use
$v(u)\le M_q^q u^{2-q}$ and take $u=M_q L^{-1/q}$.
In the notation $X_i=\xi_i/\sqrt n$, set $\alpha_q=1/2-1/q$.
Then
\begin{equation}\label{qrate}
 \left(\frac1n\sum_i\E\nm{\xi_i}_\infty^q\right)^{1/q}\le B
 \quad\Longrightarrow\quad
 \dist(W,Z)\le C B g_\Sigma n^{-\alpha_q} L^{1-1/q}.
\end{equation}

Under the rowwise bound $\max_i\E\nm{\xi_i}_\infty^q\le B^q$,
CCKK \cite[Theorem~2(i)]{CCKK} obtain the rate in \eqref{qrate}
with the additional factor $\{\log(en)\}^{\alpha_q}$.
Corollary~\ref{cor:tail} removes this factor, as anticipated in
\cite[Remark~E.1]{CCKK} under Conjecture~1. The average moment
in \eqref{qrate} suffices because the truncation cost $v(u)$
sums the tail contributions of the rows.
For fixed $q>2$ and any $B=B_n\ge2$,
the examples in \cite[Theorem~7(i)]{CCKK} attain the rate in
\eqref{qrate} up to a constant depending on $q$, for the width
regimes of Section~\ref{sec:sharp} in which the rate tends to zero.
Appendix~\ref{sec:tailproof} adapts the conditional truncation
argument of \cite[Appendix~E.1]{CCKK} to the tail function $v(u)$.

\subsection{Simultaneous confidence intervals}\label{sec:app}
Suppose $D_1,\ldots,D_n$ are i.i.d.\ observations with mean $\mu$,
known positive marginal standard deviations $\sigma_j$, and known
correlation matrix $\Sigma$. Assume $|D_{ij}-\mu_j|\le B\sigma_j$.
Write $\bar D=n^{-1}\sum_iD_i$ and let $c_\alpha$ be the
$(1-\alpha)$-quantile of $\nm Z_\infty$ for $0<\alpha<1$ and $Z\sim N(0,\Sigma)$.
The intervals
\[
  \left[\bar D_j-\frac{\sigma_j c_\alpha}{\sqrt n},\
        \bar D_j+\frac{\sigma_j c_\alpha}{\sqrt n}\right],
        \qquad j=1,\ldots,p,
\]
cover all the means with probability within $CBg_\Sigma L/\sqrt n$
of $1-\alpha$. For $X_{ij}=(D_{ij}-\mu_j)/(\sigma_j\sqrt n)$,
simultaneous coverage is the event $W\in[-c_\alpha,c_\alpha]^p$.
Each $Z_j$ has a continuous law, so $\nm Z_\infty$ has no atoms.
The assertion follows from \eqref{normalized} at this cube.

For comparison, let $Z^*=\sum_i e_i(X_i-\bar X)$, where the $e_i$ are
independent standard normals independent of the data and
$\bar X=n^{-1}\sum_iX_i$. Conditionally on the data this multiplier
statistic has law $N(0,\widehat\Sigma)$ with
$\widehat\Sigma=\sum_i(X_i-\bar X)(X_i-\bar X)^\top$. The triangle
inequality and \eqref{normalized} give
\begin{equation}\label{multiplier}
 \dist\big(\mathcal L(W),\mathcal L(Z^*\mid D_1,\ldots,D_n)\big)
 \le C\frac{B g_\Sigma L}{\sqrt n}
    +\dist\big(N(0,\Sigma),N(0,\widehat\Sigma)\big).
\end{equation}
To pass from \eqref{multiplier} to a coverage bound with a random
critical value, let $c(u)$ be the $u$-quantile
of $\nm Z_\infty$ and let $\widehat c_\alpha$ be the conditional
$(1-\alpha)$-quantile of $\nm{Z^*}_\infty$, taking left quantiles.
Suppose the Gaussian distance in \eqref{multiplier} is at most
$\varepsilon$ with probability
at least $1-\eta$, where $0<\varepsilon<\min(\alpha,1-\alpha)$.
On that event the two Gaussian distribution functions on cubes differ
by at most $\varepsilon$ at every radius. Hence
\begin{equation}\label{quantiles}
 c(1-\alpha-\varepsilon)\le\widehat c_\alpha
                           \le c(1-\alpha+\varepsilon).
\end{equation}
For radii below $c(1-\alpha-\varepsilon)$ the conditional distribution
function is less than $1-\alpha$. At $c(1-\alpha+\varepsilon)$ it is at
least $1-\alpha$. Applying \eqref{normalized} at the two deterministic
radii in \eqref{quantiles} and adding $\eta$ for the exceptional event yields
\[
 \left|\Prb\{\nm W_\infty\le\widehat c_\alpha\}-(1-\alpha)\right|
 \le CB g_\Sigma L/\sqrt n+\varepsilon+\eta .
\]
The fixed radii allow $W$ and $\widehat c_\alpha$ to use the same
observations. For Gaussian comparison and bootstrap approximation
see \cite{CCK13,CCK15,CCK17,CCKK22,Review,LM}, and for direct
bootstrap comparisons and higher-order refinements see \cite{DZ,K26}.

\subsection{Rare exits from rectangles}\label{sec:exits}
How accurately can we approximate an exit probability of size
$\alpha$? Dividing the error in \eqref{target} by $\alpha$ is costly
when $\alpha$ is small. The replication argument of Chernozhukov
and Chetverikov \cite[Lemma~2.1 and Theorem~2.2]{CCmd} turns this
cost into a logarithmic one.

\begin{corollary}[Relative error]\label{cor:relative}
Under the assumptions of Theorem~\ref{thm:main}, let $0<\alpha\le1$ and put
\[
 r_\alpha=\delta\big(g_\Sigma+\sqrt{2\log(1/\alpha)}\big)
                        \log(ep/\alpha).
\]
There are absolute constants $c,C>0$ such that, if $r_\alpha\le c$, then
\begin{equation}\label{relrate}
 \sup_{\substack{A\in\Rect_p\\ \Prb\{Z\notin A\}\ge\alpha}}
 \left|\frac{\Prb\{W\notin A\}}{\Prb\{Z\notin A\}}-1\right|
 \le C r_\alpha .
\end{equation}
\end{corollary}

For arbitrary correlations, \cite[Theorem~2.2]{CCmd} has
$\sqrt{\log(en)}\log(enp/\alpha)$ in place of $\log(ep/\alpha)$
in both \eqref{relrate} and its smallness condition. To see the role
of replication, let $u=\Prb\{Z\notin A\}$ and $k=\lfloor1/u\rfloor$.
The probability that all $k$ independent copies lie in $A$ is $(1-u)^k$.
For small $u$ this probability stays bounded away from zero, while
$k(1-u)^{k-1}$, the magnitude of the derivative with $k$ held fixed,
is of order $1/u$.
Thus an absolute bound for the product rectangle yields a relative
bound for $A$. Appendix~\ref{sec:replication} gives the proof.

\subsection{Related work}\label{sec:lit}
For general convex sets the dimension enters classical multivariate
Berry--Esseen bounds through a power of $p$ and Euclidean moments
\cite{Bentkus}. Rectangles have only $2p$ defining inequalities.
This special geometry allows logarithmic dependence on $p$.

\step{Maxima and rectangles}
Chernozhukov, Chetverikov and Kato established Gaussian and multiplier
approximations for maxima \cite{CCK13}, and then for rectangles and
sparsely convex sets \cite{CCK17}. With a fixed bound on the observations,
their rectangle bound allows $\log^7(pn)=o(n)$. Koike \cite{Koike}
obtained the sufficient condition $\log^5(ep)=o(n)$ and showed by a
skewed independent-coordinate example that convergence can fail when
$(\log p)^3/n$ tends to a positive constant. For i.i.d.\ coordinates with
vanishing odd moments and suitable
even-moment bounds, Das and Lahiri \cite{DL} obtain the wider range
$\log p=o(\sqrt n)$. They study dimension growth under more general
moment assumptions in \cite{DLmom}. Other advances include nonuniform
bounds \cite{KMB} and the randomized Lindeberg method of CCKK
\cite{CCKK22}, which gives the $n^{-1/4}$ rate up to logarithms.

\step{Covariance conditions}
Several routes led to $n^{-1/2}$ up to logarithms under
nondegeneracy assumptions. These include Stein's method \cite{FK},
the method of compositions \cite{KR}, implicit smoothing \cite{Lopes}, and
the near-optimal rectangle bounds of Chernozhukov, Chetverikov and
Koike \cite{CCKo}. Fang, Koike, Liu and Zhao \cite{FKLZ} allowed
singularity by imposing nondegeneracy on triples of coordinates.
For bounded observations with $\lambda_{\min}(\Sigma)>0$,
Aronow and Lopatto \cite[Theorem~1.1]{AL} reached
$CBL^{3/2}/(\lambda_{\min}(\Sigma)\sqrt n)$ in our normalization.

\step{Arbitrary correlations}
Gao and Zhang \cite{GZ} obtained a rate of order $n^{-1/3}$ up to
logarithms for sub-exponential coordinates. Lopes and Masini \cite{LM}
obtained $n^{-1/2}$ up to logarithms for i.i.d.\ sub-Gaussian
observations, including results on bootstrap approximation.
For independent summands, CCKK \cite{CCKK} retained the width in
\eqref{old}. Su and Sun \cite{SS} study martingale sums under
covariance conditions.
For winsorized means, Kock \cite[Lemma~B.2 and the discussion
after Theorem~4.1]{Kock} isolates a Gaussian approximation error
for a bounded sum. For $q>4$, applying \eqref{normalized} to this
term removes a factor $\sqrt{\log n}$ from its bound.

\step{Our approach}
Along the interpolation of Aronow and Lopatto
\cite[Section~4, (17)]{AL} we use two perturbations of the smooth
rectangle indicator of CCKK \cite[Section~2]{CCKK}. The heat operator
has opposite signs on the two perturbations. Each sign gives one
direction of the comparison.

\newpage
\section{Why introduce entropy?}\label{sec:idea}
\subsection{Where the logarithm enters}
For the moment we suppress the thresholds and their common translation.
Write a rectangle using $m=2p$ upper bounds by
including both signs of every coordinate. We keep the letter $\Sigma$
for the enlarged covariance. Let $f_0$ be a smooth increasing
approximation to the indicator of leaving the rectangle and put
\[
 f_t(x)=\E f_0(x+\sqrt t\,Z),\qquad
 \mathcal D=\partial_t-\tfrac12\dS,\qquad
 \dS f=\tr(\Sigma D^2f).
\]
By \eqref{heatdetail}, $\mathcal D f_t=0$. We replace $W$ gradually by Gaussian noise.
The part $Y_t$ still made of the original summands has covariance
$(1-t)\Sigma$. If $Y_t$ were Gaussian, $\E f_t(Y_t)$ would be constant.
For a sum of small vectors, Taylor expansion instead gives an error
involving third derivatives of $f_t$.

Write $p_j=\partial_j f_t>0$ and $P=\sum_j p_j$. The $p_j$ describe how
much the probability changes when we move individual faces. In any
direction $v$,
\begin{equation}\label{facechain}
 D_v^2 p_j
 =p_j(D_v\log p_j)^2+p_jD_v^2\log p_j.
\end{equation}
Our smoothing makes each $p_j$ log-concave. The two terms therefore
have opposite signs. Summing their magnitudes over $j$ and tracing
against $\Sigma$ gives two nonnegative quantities
\[
 \cI=\sum_j\frac{\nabla p_j^\top\Sigma\nabla p_j}{p_j},
 \qquad
 \cK=-\sum_j p_j\,\dS\log p_j.
\]
The first deletion formula \eqref{delete1} bounds the Taylor error by an absolute
constant times $\delta\,\E(\cI+\cK)$ at the shifted point $y$ in
\eqref{correct}. Summing \eqref{facechain} and tracing against
$\Sigma$ gives $\cI-\cK=\dS P$. It follows that
\begin{equation}\label{keyidentity}
 \cI+\cK=2\cI-\dS P.
\end{equation}
Take expectations in \eqref{keyidentity} and multiply by $1-t$.
The second deletion formula \eqref{delete2} replaces
$(1-t)\E\dS P$ by $\E Y_t^\top\nabla P$ up to an error
proportional to $\E(\cI+\cK)$. For $0<t\le1/2$ we choose the
smoothing scale so that this error can be absorbed on the left.
After averaging over threshold translations, \eqref{radial} bounds the
first derivative term by $C g_\Sigma L/\sqrt t$, which is integrable
at zero. This leaves $\cI$. Estimating two first derivatives of a
Gaussian convolution separately can cost $1/t$, and integrating that
estimate would introduce a logarithm.

\subsection{A term with a sign}
The derivative $p_j$ satisfies the same heat equation as $f_t$. The chain rule gives
an exact identity for $\Phi(u)=-u\log u$,
\begin{equation}\label{why}
 \mathcal D\sum_j \Phi(p_j)
 =-\frac12\sum_j \Phi''(p_j)\nabla p_j^\top\Sigma\nabla p_j
 =\frac12\cI .
\end{equation}
This suggests adding $a\sum_j \Phi(p_j)$ to $f_t$ with $a$ a large
constant times $\delta$. The sign of $a$ selects the direction of the
probability comparison. The new term can absorb $\delta\cI$ before we integrate in time.

A third-order Taylor expansion of this perturbation would involve
fourth derivatives of $f_t$. We can stay at third order by moving
the point of evaluation. For a smooth concave $\Phi$, set
\[
 y_j=x_j+a\Phi'(p_j(t,y)),\qquad
 V_a=f_t(y)+a\sum_j\big[\Phi(p_j)-p_j\Phi'(p_j)\big],
 \qquad p_j=p_j(t,y).
\]
Along a differentiable solution branch at fixed $t,a$, a change
in $p_j$ contributes $ap_j\Phi''(p_j)\,dp_j$
through $f_t(y)$ and its negative through the sum. Thus
$\partial_{x_j} V_a=p_j(t,y)$. The same cancellation works for time
derivatives. At $a=0$, the derivative with respect to $a$ is exactly
$\sum_j\Phi(p_j)$. Section~\ref{sec:correction} shows that the sign in
\eqref{why} persists for finite $a$ after regularizing the logarithm.

\step{Entropy in the dual variable}
The change of variables has a simple interpretation. Consider
the stationary value in $y$ and $q$ of
\begin{equation}\label{dual}
 f_t(y)+q^\top(x-y)+a\sum_j\Phi(q_j).
\end{equation}
The two stationarity equations are $q=\nabla f_t(y)$ and
$y=x+a\Phi'(q)$. Substitution gives exactly $V_a$. Differentiating
the stationary value in $x$ leaves only $q$, because the two other
partial derivatives vanish.

If $H=D^2 f_t(y)$ is invertible locally, solve for $y=y(q)$ and set
$f_t^{*,\mathrm{loc}}(q)=q^\top y(q)-f_t(y(q))$. Eliminating $y$ from
\eqref{dual} gives $x^\top q-[f_t^{*,\mathrm{loc}}(q)-a\sum_j\Phi(q_j)]$.
Thus entropy enters in the dual variable. With
$R=-\diag(\Phi''(q_j))$, differentiation along a regular branch gives
\[
 D_x^2 V_a=(H^{-1}+aR)^{-1}=H(\Id+aRH)^{-1}.
\]
Implicit differentiation of \eqref{correct} gives the last expression
even for singular $H$ by \eqref{T} and \eqref{Vder}.

\subsection{From the correction to the comparison}
Two estimates allow the covariance to be singular. One controls the
effect of deleting a summand on the Taylor error. Its proof expresses
the curvature of $-\log p_j$ as an infimum of nonnegative integrals
(Appendix~\ref{sec:stab}). The other controls the derivative in the
random direction $Y_t$. The density on the intersection of two faces contains
the reciprocal sine of the angle between their normals. The random
direction and the area of the normal sector together compensate for
this factor
(Section~\ref{sec:boundary}).

\step{Two one-sided inequalities} On an interval $[u,v]$, write
$M_+(t)$ and $M_-(t)$ for the expectations of the two corrected
functions, averaged over translations of the thresholds. If $F(t)$
is the unsmoothed exit probability, the estimates we seek have the form
\begin{equation}\label{twosigns}
 \begin{aligned}
 |F(t)-M_\pm(t)|&\le C\delta g_\Sigma L &&(t=u,v),\\
 M_+'(t)&\ge -e_+(t),\qquad M_-'(t)\le e_-(t)
     &&(u<t<v),\\
 \int_u^v(e_++e_-)(t)\,dt&\le C\delta g_\Sigma L .
 \end{aligned}
\end{equation}
Integrating \eqref{twosigns} for $M_+$ bounds $F(u)-F(v)$.
The inequality for $M_-$ bounds $F(v)-F(u)$. Both comparisons use
$F$ only at the endpoints, where atoms are allowed.

The sign estimate \eqref{gain} supplies a positive term proportional to
$\cI_\gamma$, a regularization of $\cI$. The absorption estimate
\eqref{absorb} controls the Taylor error by $\cI$ and an integrable
remainder. In \eqref{paid} the
two terms in $\cI_\gamma$ combine with a favorable sign, leaving
only the regularization error $\cI-\cI_\gamma$ and the remainder.
Table~\ref{tab:proof} identifies the sources of these estimates
and the other ingredients.

\begin{table}[!t]
\centering
\caption{Main ingredients of the proof. References to Appendices G
and H of \cite{CCKK} use the supplement of 16 November 2026.}
\label{tab:proof}
\vspace{4pt}
\small
\setlength{\tabcolsep}{4pt}
\renewcommand{\arraystretch}{1.2}
\begin{tabular}{@{}>{\raggedright\arraybackslash}p{.218\linewidth}
                    >{\raggedright\arraybackslash}p{.224\linewidth}
                    >{\raggedright\arraybackslash}p{.502\linewidth}@{}}
\toprule
Result & Origin & Role in the argument\\
\midrule
\eqref{path} and \eqref{smooth}
 & \cite[Sec.~4]{AL} and \cite[Sec.~2]{CCKK}
 & Bernoulli interpolation and logistic smoothing.\\
Lemma~\ref{lem:shell}
 & Adapted from \cite{AL,CCKK}
 & Resampling and a Gaussian comparison give a width-dependent interval bound.\\
Lemmas~\ref{lem:radial} and \ref{lem:weighted}
 & New, using \cite[App.~H]{CCKK}
 & A row partition and moving thresholds yield a bound on the expected absolute derivative.\\
Lemma~\ref{lem:stab}
 & New, using \cite{BL,CCL}
 & A variational identity compares the logarithmic curvatures at two nearby points.\\
Lemmas~\ref{lem:corr} and \ref{lem:move}
 & New
 & An implicit shift gives the sign of the heat operator and controls third derivatives.\\
Lemma~\ref{lem:delete} and Proposition~\ref{prop:compare}
 & New, on the path of \cite{AL}
 & Two deletion formulas let the signed term absorb the singular Taylor error.\\
Lemmas~\ref{lem:loss} and \ref{lem:last}
 & New estimates
 & A Gaussian score bound controls the regularization error and the second half of the interpolation.\\
Lemmas~\ref{lem:fourier} and \ref{lem:remainder}
 & Adapted from \cite[App.~G]{CCKK}
 & One- and two-coordinate estimates control a short interval for very small summands.\\
Corollary~\ref{cor:tail}
 & Adapted from \cite[App.~E.1]{CCKK}
 & Conditional truncation transfers the rate to a tail second-moment bound.\\
Corollary~\ref{cor:relative}
 & Adapted from \cite[Sec.~2]{CCmd}
 & Replication turns the absolute error into a relative error.\\
\bottomrule
\end{tabular}
\end{table}

\newpage
\section{Smoothing and interpolation}\label{sec:setup}

\subsection{Coordinates and scales}
Replace $X_i$ by $(X_i,-X_i)$ and likewise for $W,Z$. From now until
Appendix~\ref{sec:corollaries}, write $m=2p$, $L=\log(em)$ and
$g=\E\nm Z_\infty$. This changes the logarithm by at most an absolute
factor and leaves $g$ unchanged. A closed bounded rectangle
$\prod_j [l_j,r_j]$ corresponds to the event $W\le b$ with
$b=(r,-l)$ in the enlarged coordinates. It suffices to compare its
complement $\{\max_j(W_j-b_j)>0\}$ with the Gaussian counterpart,
uniformly over $b\in\R^m$. For a general nonempty rectangle, move each finite open endpoint
inward by $1/k$ and close it, retain the original closed endpoints,
and intersect with $[-k,k]^p$. These closed rectangles, empty if
necessary, increase to the given rectangle. Continuity from below
works for both laws, including atoms on closed faces.

Write $\Sigma=UU^\top$ for the enlarged covariance, where $U$ has
full column rank $r$ and unit rows $u_j^\top$. Put
$\rho_{jk}=u_j^\top u_k$. Take $Z=UG$ with $G\sim N(0,I_r)$ independent of all the $X_i$.
For any $v\in\ker\Sigma$ the nonnegative numbers
$\E(v^\top X_i)^2$ sum to zero. Applying this to a basis of the
kernel shows that all $X_i$ lie in the range of $U$ almost surely.
With $U^\dagger=(U^\top U)^{-1}U^\top$, put $\zeta_i=U^\dagger X_i$.
Then $X_i=U\zeta_i$ and
\begin{equation}\label{factor}
 \sum_i\E\zeta_i\zeta_i^\top
 =U^\dagger\Sigma (U^\dagger)^\top=I_r,\qquad
 \sum_i\E|\zeta_i|^2=r .
\end{equation}
In Appendix~\ref{sec:middle} we sum the squared lengths in
\eqref{factor} before estimating the error. This keeps the bound
uniform in the positive eigenvalues of $\Sigma$.

Here $|\cdot|$ denotes Euclidean length and $D_v$ the derivative along
$v$. For a quadratic form $Q$ with matrix $Q_0$, write
$\tr_S Q=\tr(SQ_0)$. If $S=\sum_\alpha v_\alpha v_\alpha^\top$ then
$\tr_S Q=\sum_\alpha Q(v_\alpha)$. Thus a comparison of quadratic
forms can be traced against a singular covariance matrix.

By the trivial bound $\dist\le1$, we may assume $\delta gL\le c_*$
for a sufficiently small absolute $c_*$. Fix
\begin{equation}\label{scales}
 h=A\delta,\qquad w=hL,\qquad
 \ip{q}=\frac1{2w}\int_{-w}^{w}q(s)\,ds .
\end{equation}
Averaging over $s$ allows the faces to move a distance of order $w$
during the correction. We choose the multiplier $B_0$ in
$|a|=B_0\delta$, then $A$, then $c_*$ as in \eqref{choices}.
In particular, $w\le1$.

\subsection{The comparison path}
We use the interpolation of Aronow and Lopatto \cite[Section~4, equation~(17)]{AL} and
the logistic smoothing of CCKK \cite[Section~2]{CCKK}. In the
notation of \cite[equation~(18) and Figure~1]{CCKK} the initial
Gaussian variance is set to zero.
At each $t\in[0,1]$ let $\eta_i$ be independent Bernoulli variables of
mean $\beta$, independent of the $X_i$ and $G$. Set
\begin{equation}\label{path}
 d=1+t,\quad \beta=\frac{1-t}{(1+t)^2},\quad
 Y=Y_t=d\sum_i \eta_i X_i,\quad Y_i=Y-d\eta_iX_i .
\end{equation}
Here $Y_i$ denotes the sum with row $i$ deleted. A coordinate of $Y$
is denoted by $(Y)_j$. All expectations at time $t$ depend only on
the law in \eqref{path} at that time.
The identities
\begin{equation}\label{calib}
 \beta d^2=1-t,\qquad \beta d^3=1-t^2
\end{equation}
determine the second and third moments of the path. Since
$\E[\eta_iX_i]=0$, a term in either moment vanishes if it contains
a row exactly once. Using $\eta_i^2=\eta_i^3=\eta_i$ and
\eqref{calib} gives, for every deterministic $v$,
\[
 \Cov(Y)=(1-t)\Sigma,\qquad
 \E(v^\top Y)^3=(1-t^2)\sum_i\E(v^\top X_i)^3 .
\]
The covariance of $Y+\sqrt t\,Z$ is constant, while the derivative
of the third-moment coefficient vanishes at zero. We use the latter fact only in
Appendix~\ref{sec:middle}.
For fixed thresholds $b$ our goal is to bound $|F(1)-F(0)|$, where
\begin{equation}\label{exitprob}
 F(t)=\Prb\{\max_j (Y+\sqrt t\,Z-b)_j>0\}.
\end{equation}

Define the logistic weights and their Gaussian smoothings by
\begin{align}
 \pi_0(x)&=\left(1+\sum_{k=1}^m e^{x_k/h}\right)^{-1},
 &\pi_j(x)&=e^{x_j/h}\pi_0(x),\nonumber\\
 f_0(x)&=1-\pi_0(x),&
 w_j(x)&=\partial_j f_0(x)=\pi_0(x)\pi_j(x)/h,\label{smooth}\\
 f_t(x)&=\E_G f_0(x+\sqrt t\,UG),&
 p_j(t,x)&=\partial_j f_t(x)=\E_G w_j(x+\sqrt t\,UG).\nonumber
\end{align}
The Gaussian in each convolution is independent of its argument.
Differentiation takes place in the $r$ independent Gaussian coordinates.
For $t>0$, writing $z=x+\sqrt t\,UG$ gives
\begin{equation}\label{heatdetail}
 \partial_t f_t(x)
 =\frac{1}{2\sqrt t}\sum_{\alpha=1}^r
     \E_G G_\alpha D_{Ue_\alpha}f_0(z)
 =\frac12\sum_{\alpha=1}^r \E_G D_{Ue_\alpha}^2 f_0(z)
 =\tfrac12\dS f_t(x).
\end{equation}
Gaussian integration by parts gives the second equality in
\eqref{heatdetail}. Each spatial derivative of $f_0$ is bounded
for fixed $m,h$, by $\partial_k\pi_j=h^{-1}\pi_j(\one_{\{j=k\}}-\pi_k)$
for $j\ge0$, $k\ge1$. Integrate \eqref{heatdetail} over $[\epsilon,t]$
and let $\epsilon\downarrow0$. Dominated convergence gives
$f_t-f_0=\frac12\int_0^t\dS f_u\,du$, so \eqref{heatdetail} holds
at zero with a right derivative. The derivative bounds also justify
spatial differentiation under the integral.

For independent mean-one exponentials $E_0,\ldots,E_m$, put
$\tau_j=h\log(E_j/E_0)$. Then
\begin{equation}\label{exp}
 \pi_0(x)=\Prb\{x_j\le\tau_j\ \text{for all }j\},\qquad
 \E\nm{\tau}_\infty\le ChL .
\end{equation}
Conditionally on $E_0=z$, the event in \eqref{exp} has probability
$\exp(-z\sum_j e^{x_j/h})$. Integrating against $e^{-z}\,dz$
gives $\pi_0(x)$ by \eqref{smooth}. To bound the maximum, use
$\Prb\{|\log E_j|>u\}=1-e^{-e^{-u}}+e^{-e^u}\le 2e^{-u}$ for $u\ge0$.
Consequently
\[
 \E\nm\tau_\infty
 \le 2h\int_0^\infty\min\{1,2(m+1)e^{-u}\}\,du
 \le ChL.
\]

\subsection{Two boundary estimates}
We record the estimates needed for the comparison. Their proofs are
in Section~\ref{sec:boundary}. The first combines the resampling
idea of \cite[Section~2]{AL} with the width dependence in
\cite[Appendix~C, in particular Lemma~C.2]{CCKK}.

\begin{lemma}[Intervals]\label{lem:shell}
Let $V=\sum_i v_i$ be a sum of independent centered vectors in $\R^m$
with $\nm{v_i}_\infty\le b_*$ almost surely and
$\min_j\Var(V_j)\ge c_1>0$. For a nonempty set of indices $J$,
deterministic thresholds $b_j$ and a bounded interval $I$,
\begin{equation}\label{intrinsicinterval}
 \Prb\{\max_{j\in J}(V_j-b_j)\in I\}
 \le \frac4{c_1}(|I|+4b_*)\,\E\nm V_\infty .
\end{equation}
For a centered Gaussian $V$ with the same lower variance bound,
\eqref{intrinsicinterval} holds with $b_*=0$.

If in addition $\Cov(V)\preceq C_1\Sigma$, then
\begin{equation}\label{maxcomparison}
 \E\nm V_\infty\le C\big(\sqrt{C_1}\,g+b_*L\big)
\end{equation}
with an absolute $C$. For Gaussian $V$ one can take $C=1$.
Neither estimate requires a smallness condition.
\end{lemma}

For $b_*\le C_1\delta$ and $\delta gL\le 1$,
\eqref{width} implies $b_*L\le C_1/g\le(\pi/2)C_1g$.
Combining \eqref{intrinsicinterval} and \eqref{maxcomparison} gives
\begin{equation}\label{shell}
 \Prb\{\max_{j\in J}(V_j-b_j)\in I\}\le Cg(|I|+\delta).
\end{equation}
The Gaussian version has $|I|$ in place of $|I|+\delta$.
Here $C$ depends only on $c_1,C_1$, independently of $A$ and $B_0$.

Write $M_t=\max_j(Y+\sqrt t\,Z-b)_j$, so $F(t)=\Prb\{M_t>0\}$.
For $t\le1/2$, condition on $Z$ and apply \eqref{shell} to $Y$,
whose summands are bounded by $2\delta$ and whose covariance is
$(1-t)\Sigma$ by \eqref{path}--\eqref{calib}. For $t\ge1/2$, condition
on $Y$ and apply the Gaussian case of \eqref{shell} to $\sqrt t\,Z$.

Take $\tau$ independent of $(Y,Z)$. By \eqref{smooth} and
\eqref{exp}, $\E f_t(Y-b+s\one)$ is the probability that
$\max_j(Y+\sqrt t\,Z-b+s\one-\tau)_j>0$. The two exit indicators
can differ only if $|M_t|\le d_s=|s|+\nm\tau_\infty$. Conditional
on $\tau$, \eqref{shell} bounds this probability by $Cg(2d_s+\delta)$.
Averaging and applying \eqref{exp} gives, uniformly for $|s|\le2w$,
\begin{equation}\label{end}
 \big|\E f_t(Y-b+s\one)-F(t)\big|\le Cgw .
\end{equation}

The constant in \eqref{end} is uniform in $A,B_0$ since
$\E\nm\tau_\infty\le Cw$ and $\delta\le h\le w$ by
\eqref{exp} and \eqref{scales}.

We use two directions to differentiate $P(t,y)=\sum_j p_j(t,y)$.
For $t\le1/2$, the direction $Y$ arises in the deletion identity
\eqref{stein}. For $t\ge1/2$, splitting the Gaussian convolution
into equal parts gives the direction $Z'$ in \eqref{halftrace}.

\begin{lemma}[A derivative in a random direction]\label{lem:radial}
Assume $A\ge1$ and $\delta gL\le1/\sqrt{32\pi}$.
Fix $t$ and let $Z'$ be a copy of $Z$ independent of the observations
and the Bernoulli variables. Choose $(S,V)$ from one of the two cases
\[
 \begin{array}{lll}
 0\le t\le1/2 & S=Y, & V=Y,\\[2pt]
 1/2\le t\le1 & S=Y+\sqrt{t/2}\,Z', & V=Z'.
 \end{array}
\]
Write $\mathcal F_t=\sigma\big((X_i,\eta_i)_{i=1}^n,Z'\big)$ for the
information available before smoothing. The standard normal vector $G$
in \eqref{smooth}, the exponentials in \eqref{exp}, and $\mathcal F_t$
are mutually independent.
Let $y$ be measurable with respect to
$\mathcal B([-w,w])\otimes\mathcal F_t$ and have absolutely continuous
paths almost surely. Suppose that, almost surely,
\begin{equation}\label{tubeassum}
 \nm{y(s)-(S-b+s\one)}_\infty\le w,\qquad
 \partial_s y_j(s)\ge\tfrac12\quad\text{a.e.},\qquad 1\le j\le m .
\end{equation}
For every $0<\sigma\le1$ we have
\begin{equation}\label{radial}
 \ip{\E P(\sigma^2,y)}\le Cg,\qquad
 \ip{\E|V^\top\nabla P(\sigma^2,y)|}\le CgL/\sigma .
\end{equation}
The constant is uniform in $A,B_0$ and in the deterministic
scale $\sigma$. We will take $\sigma=\sqrt t$ in the first case
when $t>0$, and $\sigma=\sqrt{t/2}$ in the second.
\end{lemma}

In Section~\ref{sec:correction} the entropy correction moves each face
by an amount that depends on the sum. Condition \eqref{tubeassum}
allows this dependence and ensures that each face moves at speed at
least $1/2$ as we vary $s$.

\section{The corrected test function}\label{sec:correction}

\subsection{Two quadratic forms}
Fix $t$ and evaluate the following quantities at $y$. Write
$f=f_t$, $\pp=(p_1,\ldots,p_m)^\top=\nabla f$, $P=\sum_j p_j$,
$H=D^2f$, $D=\diag(p_j)$ and $\nm v_D^2=v^\top Dv$. Define
\begin{align}
 I(v)&=\sum_jp_j(D_v\log p_j)^2=\nm{D^{-1}Hv}_D^2,\nonumber\\
 K_j(v)&=-D_v^2\log p_j,\quad
 K(v)=\sum_jp_j K_j(v),\quad J(v)=I(v)+K(v). \label{forms}
\end{align}
Their traces against $\Sigma$ are denoted by $\cI,\cK,\cJ$, so
$\cI=\sum_{\alpha=1}^r I(Ue_\alpha)$. We use subscripts such as $J_y$
to specify the evaluation point, and suppress $t$ when fixed.
By \eqref{forms}, $(D^{-1}Hv)_j=D_v\log p_j$. Substituting
$D_v^2\log p_j=-K_j(v)$ into \eqref{facechain} and summing over $j$
gives the Hessian of $P$. Taking the trace against $\Sigma$ gives
\begin{equation}\label{difference}
 D^2P[v,v]=I(v)-K(v),\qquad \dS P=\cI-\cK.
\end{equation}

Measuring each error relative to $J_y(v)$ lets us sum the errors
even in directions of small variance.

\begin{lemma}[Stability under small translations]\label{lem:stab}
The forms $K_j$ are nonnegative. For all $t\in[0,1]$,
\begin{equation}\label{basic}
 \nm{D^{-1}H}_{\infty\to\infty}\le 3/h,\qquad
 -D/h\preceq H\preceq D/h,\qquad J(v)\le 3\nm v_D^2/h^2.
\end{equation}
For $\eta=\nm{y'-y}_\infty/h\le1$,
\begin{subequations}
\begin{align}
 e^{-C\eta}K_{j,y}(v)\le K_{j,y'}(v)&\le e^{C\eta}K_{j,y}(v),
 \qquad J_{y'}(v)\le C J_y(v),\label{stability}\\
 |(D^2P(y')-D^2P(y))[v,v]|&\le C\eta J_y(v). \label{Pdiff}
\end{align}
\end{subequations}
For all $z,v$,
\begin{equation}\label{cubebase}
 |D^3f[z,v,v]|\le\nm z_\infty J_y(v).
\end{equation}
\end{lemma}

The matrix bounds in \eqref{basic} imply
$\nm{D^{-1}H}_{D\to D}=\nm{D^{-1/2}HD^{-1/2}}_{2\to2}\le 1/h$.
The third derivative bound follows from \eqref{facechain} and
$K_j\ge0$. For the translation estimate \eqref{stability}, the
variational identity \eqref{varprinciple} in Appendix~\ref{sec:stab}
allows a multiplicative comparison even when $K_{j,y}(v)$ is small.

\subsection{An implicit change of variables}
Fix a time interval and a constant $M$ such that $p_j(t,y)\le M$
for all $j,y$ and all $t$ in the interval. Set
\begin{subequations}
\begin{equation}\label{regdef}
 N=m^4,\qquad \gamma=M N^{-8},\qquad
 \ell(u)=\log\frac{M+\gamma}{u+\gamma},\qquad
 c_\gamma(u)=u-\gamma\log(1+u/\gamma).
\end{equation}
For $0\le u\le M$, \eqref{regdef} gives
$0\le\ell(u)\le\log(1+N^8)\le33L$.
The regularized entropy $\mathcal H(u)=u\ell(u)+c_\gamma(u)$ satisfies
$\mathcal H'(u)=\ell(u)$ and $\mathcal H''(u)=-1/(u+\gamma)$.
Substituting $\Phi=\mathcal H$ in \eqref{dual} gives, for $|a|\le B_0\delta$,
\begin{equation}\label{correct}
 \begin{aligned}
 y=y_a(t,x)&=x+a\ell(\pp(t,y)),\\
 V_a(t,x)&=f_t(y)+a\sum_j c_\gamma(p_j(t,y)).
 \end{aligned}
\end{equation}
Here $\ell$ acts coordinatewise. We hold $M$ and $\gamma$ fixed
when differentiating in $t$. At the solution $y$ define
\begin{equation}\label{defIg}
 R=\diag\big((p_j+\gamma)^{-1}\big),\qquad
 I_\gamma(v)=|R^{1/2}Hv|^2,\qquad
 \cI_\gamma=\tr_\Sigma I_\gamma .
\end{equation}
\end{subequations}
Since $R\preceq D^{-1}$, \eqref{forms} and \eqref{defIg} imply
$I_\gamma(v)\le I(v)$.

\begin{lemma}[The sign of the correction]\label{lem:corr}
If $A\ge\max\{34B_0,8\}$, then \eqref{correct} has
a unique smooth solution, with $\nm{y-x}_\infty\le w$. For $T=D_xy$,
\begin{align}
 T&=(\Id+aRH)^{-1},\qquad \nm{T-\Id}_{\infty\to\infty}\le 1/2,
 \qquad \nm{Tv-v}_D\le C |a|\sqrt{I(v)},\label{T}\\
 \nabla_x V_a&=\pp(t,y),\qquad D_x^2V_a=H T,\qquad
 \partial_t V_a=\tfrac12\dS f_t(y).\label{Vder}
\end{align}
Moreover,
\begin{equation}\label{bracket}
 f_t(x-w\one)\le V_a(t,x)\le f_t(x+w\one).
\end{equation}
For $a\ne0$ we have, in every direction $v$,
\begin{equation}\label{gain}
 \frac{|a|I_\gamma(v)}{1+|a|/h}
 \le \operatorname{sgn}(a)\,v^\top(H-HT)v
 \le \frac{|a|I_\gamma(v)}{1-|a|/h}.
\end{equation}
\end{lemma}

\begin{proof}
\step{Existence}
By \eqref{regdef} and \eqref{defIg}, the Jacobian of $\ell(\pp)$ is
$-RH$. Writing $RH=(RD)D^{-1}H$ and using $0\preceq RD\preceq\Id$
in \eqref{basic} gives
$\nm{RH}_{\infty\to\infty}\le3/h$ and $\nm{RH}_{D\to D}\le1/h$.
Since $3|a|/h\le3B_0/A\le1/4$, the fixed point map in
\eqref{correct} is a contraction in maximum norm.
Its unique solution satisfies
$\nm{y-x}_\infty\le33|a|L\le w$ by \eqref{regdef} and \eqref{scales}.

The implicit function theorem applies to \eqref{correct} since
$\Id+aRH$ is invertible. At time endpoints the derivatives are
one-sided. Implicit differentiation gives $T=(\Id+aRH)^{-1}$.
The Neumann series bounds $\nm{T-\Id}_{\infty\to\infty}$ by
$(3|a|/h)/(1-3|a|/h)\le1/2$ and $\nm T_{D\to D}$ by
$(1-|a|/h)^{-1}\le2$, with $D$ fixed at $y$. The estimate for
$\nm{Tv-v}_D$ in \eqref{T} follows from $T-\Id=-aTRH$ and
\[
 \nm{RHv}_D^2=\sum_j\frac{p_j(Hv)_j^2}{(p_j+\gamma)^2}
 \le\sum_j\frac{(Hv)_j^2}{p_j}= I(v).
\]

\step{Cancellation}
Write $d\pp=\partial_t\pp\,dt+H\,dy$ for the total differential.
By \eqref{heatdetail}, \eqref{regdef} and \eqref{correct},
\begin{align*}
 dy&=dx+\ell(\pp)\,da-aR\,d\pp,\\
 d f_t(y)&=\tfrac12\dS f_t(y)\,dt+\pp^\top dx
              +\pp^\top\ell(\pp)\,da-a\pp^\top R\,d\pp,\\
 d\Big(a\sum_j c_\gamma(p_j)\Big)
   &=\sum_j c_\gamma(p_j)\,da+a\pp^\top R\,d\pp .
\end{align*}
Since $c_\gamma'(u)=u/(u+\gamma)$, the terms in $d\pp$ cancel. Thus
\begin{equation}\label{totalV}
 dV_a=\pp^\top dx+\tfrac12\dS f_t(y)\,dt
       +\sum_j\mathcal H(p_j)\,da .
\end{equation}
Reading the coefficients of $dx$ and $dt$ in \eqref{totalV}
and differentiating $\nabla_x V_a=\pp(t,y)$ in $x$ proves
\eqref{Vder}. The identity $(\Id+aHR)H=H(\Id+aRH)$ implies
$HT=T^\top H$.

\step{Comparison at fixed time}
By \eqref{regdef}, $0\le c_\gamma(u)\le u$ and
$0\le\mathcal H(u)\le(33L+1)u$ on $[0,M]$. Hence \eqref{totalV}
gives $0\le\partial_a V_a\le34L D_{\one}V_a$.
The map $u\mapsto V_u(t,x)$ is nondecreasing, whereas
$u\mapsto V_u(t,x+34L(a-u)\one)$ is nonincreasing.
Evaluating both maps at $0$ and $a$ yields
\[
 \begin{array}{ll}
 f_t(x)\le V_a(t,x)\le f_t(x+34La\one), & a\ge0,\\
 f_t(x+34La\one)\le V_a(t,x)\le f_t(x), & a\le0 .
 \end{array}
\]
Since $34L|a|\le w$ by \eqref{scales}, monotonicity of $f_t$ in
\eqref{smooth} gives \eqref{bracket}.

\step{Sign}
Put $S=R^{1/2}HR^{1/2}$. Multiplying the two matrix inequalities in
\eqref{basic} on each side by $R^{1/2}$ and using $RD\preceq\Id$
gives $-\Id/h\preceq S\preceq\Id/h$. From \eqref{T},
$TR^{1/2}=R^{1/2}(\Id+aS)^{-1}$. Consequently
\begin{equation}\label{resolvent}
 H-HT=aHTRH=aHR^{1/2}(\Id+aS)^{-1}R^{1/2}H .
\end{equation}
For $q=R^{1/2}Hv$, \eqref{resolvent} yields
\[
 \operatorname{sgn}(a)\,v^\top(H-HT)v
 =|a|q^\top(\Id+aS)^{-1}q .
\]
The eigenvalues of $\Id+aS$ lie in
$[1-|a|/h,1+|a|/h]$. Since $|q|^2=I_\gamma(v)$ by \eqref{defIg},
the spectral theorem gives both bounds in \eqref{gain}.
\end{proof}

By \eqref{Vder}, $\mathcal D V_a=\tfrac12\tr(\Sigma(H-HT))$.
Tracing \eqref{gain} against $\Sigma$ and using $|a|/h\le1/34$
gives $\operatorname{sgn}(a)\mathcal D V_a\ge |a|\cI_\gamma/4$.
To use this inequality in a Taylor expansion we need estimates
at two points separated by a single summand.

\begin{lemma}[Moving the base point]\label{lem:move}
Under the assumptions of Lemma~\ref{lem:corr}, fix $t,a$ and
write $y=y_a(t,x)$ and $T(x)=D_xy_a(t,x)$.
If $\nm z_\infty\le4\delta$, then
\begin{align}
 \big|(D_x^2 V_a(t,x+z)-D_x^2 V_a(t,x))[v,v]\big|
 &\le C\nm z_\infty J_y(v), \label{hessmove}\\
 \big|D^2P(y_a(t,x+z))[v,T(x+z)v]-D^2P(y)[v,v]\big|
 &\le C\frac{\nm z_\infty+|a|}{h}J_y(v).\label{tracechange}
\end{align}
\end{lemma}
\begin{proof}
First, \eqref{basic} and \eqref{T} give
$J_y((T-\Id)v)\le Ch^{-2}\nm{(T-\Id)v}_D^2
\le C(a/h)^2I_y(v)$. The square root of a nonnegative quadratic
form is a seminorm, so $\sqrt{J_y(Tv)}\le\sqrt{J_y(v)}
+\sqrt{J_y((T-\Id)v)}$. Thus
\begin{equation}\label{TJ}
 J_y((T-\Id)v)\le C(a/h)^2 I_y(v),\qquad J_y(Tv)\le C J_y(v).
\end{equation}
For a displacement in direction $z$ write $d$ for $D_z$ in the
$x$ variable. Then $dy=Tz$ and $d\pp=HTz$. Differentiating the
inverse matrix and the diagonal entries of $R$ gives
\begin{equation}\label{diffT}
 dT=-aT(dR\,H+R\,dH)T,\qquad
 dR=-\diag\big((HTz)_j/(p_j+\gamma)^2\big).
\end{equation}
The relation $HT=T^\top H$ implies
$\Id-aHTR=\Id-aT^\top HR=T^\top$. Substituting \eqref{diffT} gives
\begin{equation}\label{diffHT}
 \begin{aligned}
 d(HT)&=(dH)T-aHT(dR)HT-aHTR(dH)T\\
      &=T^\top(dH)T-aHT(dR)HT .
 \end{aligned}
\end{equation}
Apply \eqref{diffHT} to $v$ on both sides. Using $dy=Tz$ and
the formula for $dR$ in \eqref{diffT} gives
\begin{equation}\label{third}
 D_x^3V_a[z,v,v]=D^3 f[Tz,Tv,Tv]
  +a\sum_j\frac{(HTz)_j(HTv)_j^2}{(p_j+\gamma)^2}.
\end{equation}
For the first term in \eqref{third}, \eqref{cubebase}, \eqref{T}
and \eqref{TJ} give
\[
 |D^3f[Tz,Tv,Tv]|\le\nm{Tz}_\infty J_y(Tv)
 \le C\nm z_\infty J_y(v).
\] For the sum in
\eqref{third}, \eqref{basic} and \eqref{T} give
$|(HTz)_j|\le 3p_j\nm{Tz}_\infty/h\le 6p_j\nm z_\infty/h$.
It follows that
\[
 |a|\sum_j\frac{|(HTz)_j|(HTv)_j^2}{(p_j+\gamma)^2}
 \le\frac{6|a|}h\nm z_\infty
      \sum_j\frac{(HTv)_j^2}{p_j+\gamma}
 \le C\nm z_\infty J_y(v),
\]
where $\sum_j(HTv)_j^2/(p_j+\gamma)=I_\gamma(Tv)\le J_y(Tv)$
by \eqref{defIg} and \eqref{forms}, and \eqref{TJ} controls $J_y(Tv)$.
Along $x+\theta z$, $0\le\theta\le1$, \eqref{T} bounds the change
in $y$ by $2\nm z_\infty\le h$ in maximum norm. Applying
\eqref{stability} along this segment and integrating \eqref{third}
gives \eqref{hessmove}.

For \eqref{tracechange}, polarize \eqref{difference} and apply
Cauchy--Schwarz first to $I$ and $K$, then to the sum of two products,
\begin{equation}\label{mixedP}
 |D^2P[u,v]|\le\sqrt{I(u)I(v)}+\sqrt{K(u)K(v)}
 \le\sqrt{J(u)J(v)} .
\end{equation}
Set $y'=y_a(t,x+z)$ and $T'=T(x+z)$. By linearity in the second argument,
the difference on the left of \eqref{tracechange} is the absolute
value of
\[
 D^2P(y')[v,(T'-\Id)v]+(D^2P(y')-D^2P(y))[v,v].
\]
At $y'$, \eqref{mixedP} and \eqref{TJ} bound the term
containing $T'-\Id$ by $C(|a|/h)J_{y'}(v)$ in absolute value.
By \eqref{T}, $\nm{y'-y}_\infty/h\le2\nm z_\infty/h\le1$.
Using \eqref{stability} for $J_{y'}$ and \eqref{Pdiff} for
$D^2P(y')-D^2P(y)$ proves \eqref{tracechange}.
\end{proof}

\section{Comparing the corrected expectations}\label{sec:absorb}
For $M$ fixed, write
\[
 \begin{array}{ll}
 x=Y-b+s\one, & x_i=Y_i-b+s\one,\\
 y=y_a(t,x),  & y_i=y_a(t,x_i).
 \end{array}
 \qquad m_a(t,s)=\E V_a(t,x).
\]
For $a=0$ the test function is $V_0=f_t$ for every $M$.
Deleting one summand serves two purposes. Equation \eqref{delete1}
controls the derivative of the corrected expectation. Equation
\eqref{delete2} gives an approximate integration by parts formula for $Y$.

\begin{lemma}[Two deletion formulas]\label{lem:delete}
Suppose $A\ge \max\{34B_0,8\}$ and $|a|\le B_0\delta$.
Uniformly in $s$ and $t$ in the given interval,
\begin{align}
 \left|\partial_t m_a(t,s)-\tfrac12\E\tr\{\Sigma(H-HT)\}\right|
 &\le C\delta\,\E\cJ(y),\label{delete1}\\
 \left|\E Y^\top\nabla P(y)-(1-t)\E(\cI-\cK)(y)\right|
 &\le C\frac{\delta+|a|}{h}\,\E\cJ(y).\label{delete2}
\end{align}
In \eqref{delete1}, $H$ is evaluated at $y$ and $T$ at $(t,x)$.
Both constants can be bounded by a single absolute number $C_0\ge1$,
independent of $A,B_0,M$.
\end{lemma}
\begin{proof}
\step{Differentiating the path}
For a function $q$ on the Bernoulli cube, write $\boldsymbol\eta=(\eta_1,\ldots,\eta_n)$
and let $\boldsymbol\eta^{i,e}$ be $\boldsymbol\eta$ with coordinate $i$ set to $e$.
For fixed $q$, the expectation under \eqref{path} is multilinear
in the $n$ success probabilities. Its partial derivative in probability
$i$ is the difference between the expectations with that probability
set to one and to zero. Varying all probabilities along $\beta(t)$ gives
\begin{subequations}
\begin{equation}\label{bernDiff}
 \frac{d}{dt}\E_\beta q(\boldsymbol\eta)
 =\beta'\sum_i\E_\beta\{q(\boldsymbol\eta^{i,1})-q(\boldsymbol\eta^{i,0})\}.
\end{equation}
For fixed $\boldsymbol\eta$, \eqref{Vder} and $d'=1$ give
\[
 \frac{d}{dt} V_a(t,x)
 =\tfrac12\dS f_t(y)+\sum_i\eta_i D_xV_a(t,x)[X_i].
\]
Averaging the $i$th summand over $\eta_i$ gives
$\beta D_x V_a(t,x_i+dX_i)[X_i]$. Adding the contribution from
\eqref{bernDiff} yields, with the time argument suppressed,
\begin{align}
 \partial_t m_a={}&\tfrac12 \E\dS f_t(y)
  +\beta'\sum_i\E[V_a(x_i+dX_i)-V_a(x_i)]\nonumber\\
 &+\beta\sum_i \E D_xV_a(x_i+dX_i)[X_i].\label{exact}
\end{align}
\end{subequations}
For fixed $n,m,h,b$, the rows are bounded and all the arguments of the
smooth functions range over a compact set. Differentiation under the
expectation is therefore justified, with one-sided derivatives at the
endpoints.

\step{The two Taylor remainders}
For a fixed realization put $G_i(u)=V_a(t,x_i+u X_i)$, $0\le u\le d$.
Taylor's formula for $G_i(d)$ and $G_i'(d)$ gives integrals of
$G_i''(u)$ with weights $d-u$ and $1$, respectively. Separating the
constant $G_i''(0)$ in each integral gives the $i$th pair in
\eqref{exact} before taking expectations,
\begin{equation}\label{delerror}
 \begin{aligned}
 &\beta'\{G_i(d)-G_i(0)\}+\beta G_i'(d)\\
 &\quad=(\beta'd+\beta)G_i'(0)+(\tfrac12\beta'd^2+\beta d)G_i''(0)+\mathcal E_i,\\
 &\mathcal E_i=\int_0^d [\beta'(d-u)+\beta]\{G_i''(u)-G_i''(0)\}\,du .
 \end{aligned}
\end{equation}
Since $X_i$ is centered and independent of $x_i$,
$\E[G_i'(0)\mid x_i]=\nabla_x V_a(t,x_i)^\top\E X_i=0$.
By \eqref{calib}, the coefficient of $G_i''(0)$ in
\eqref{delerror} is $(\beta d^2)'/2=-1/2$. Moreover,
\[
 |G_i''(u)-G_i''(0)|
 \le Cu\nm{X_i}_\infty J_{y_i}(X_i)\le Cu\delta J_{y_i}(X_i)
\]
by \eqref{hessmove} with $z=uX_i$ and $v=X_i$. From
\eqref{path}, $d\le2$ and $|\beta'|=(3-t)/(1+t)^3\le3$.
Thus \eqref{delerror} gives $|\mathcal E_i|\le C\delta J_{y_i}(X_i)$,
and the two sums in \eqref{exact} together equal
\begin{equation}\label{delexp}
 -\tfrac12\sum_i\E D_x^2V_a(x_i)[X_i,X_i]
 +O\left(\delta\sum_i\E J_{y_i}(X_i)\right).
\end{equation}

\step{Summing before estimating}
Put $\Sigma_i=\Cov(X_i)$ and let $\mathcal F_i$ be generated by
$(X_k,\eta_k)$ for $k\ne i$. If $Q_i$ is any integrable
$\mathcal F_i$-measurable quadratic form with matrix $A_i$, then
\begin{equation}\label{condtrace}
 \E[Q_i(X_i)\mid\mathcal F_i]
 =\tr\{A_i\E[X_iX_i^\top\mid\mathcal F_i]\}=\tr_{\Sigma_i}Q_i .
\end{equation}
Since $y_i$ is $\mathcal F_i$-measurable, we can apply
\eqref{condtrace} to $J_{y_i}$. On the full probability space,
$\nm{x-x_i}_\infty\le2\delta$ by \eqref{path}, so
$\nm{y-y_i}_\infty\le4\delta$ by \eqref{T}. Hence
\eqref{stability} implies $J_{y_i}\le C J_y$ pointwise as quadratic
forms. Taking traces against $\Sigma_i\succeq0$ gives
\begin{subequations}
\begin{equation}\label{aggr}
 \sum_i\E J_{y_i}(X_i)=\sum_i\E\tr_{\Sigma_i}J_{y_i}
 \le C\sum_i\E\tr_{\Sigma_i}J_y=C\E\cJ(y).
\end{equation}
For the first sum in \eqref{delexp}, set $\mathsf H_x=D_x^2V_a(t,x)$.
Apply \eqref{condtrace} at $x_i$ and use $\Sigma=\sum_i\Sigma_i$.
Then
\begin{equation}\label{aggrH}
 \begin{aligned}
 \left|\sum_i\E \mathsf H_{x_i}[X_i,X_i]-\E\tr(\Sigma \mathsf H_x)\right|
 &=\left|\sum_i\E\tr\{\Sigma_i(\mathsf H_{x_i}-\mathsf H_x)\}\right|\\
 &\le C\delta\sum_i\E\tr_{\Sigma_i}J_{y_i}
 \le C\delta\E\cJ(y).
 \end{aligned}
\end{equation}
\end{subequations}
The first inequality in \eqref{aggrH} follows by tracing
\eqref{hessmove} with base $x_i$ and increment $d\eta_i X_i$
against $\Sigma_i$. The second follows from \eqref{aggr}.
Substitution of \eqref{aggr} and \eqref{aggrH} into \eqref{delexp}
leaves $-\tfrac12\E\tr(\Sigma HT)$ with error at most
$C\delta\E\cJ(y)$, since $\mathsf H_x=HT$ by \eqref{Vder}.
Adding $\tfrac12\E\tr(\Sigma H)$ in \eqref{exact} proves \eqref{delete1}.

\step{An integration by parts for the sum}
Average the $i$th term of $Y^\top\nabla P(y)$ in \eqref{path}
over $\eta_i$. Since $\E X_i^\top\nabla P(y_i)=0$ by independence,
\[
 \E Y^\top\nabla P(y)=\beta d\sum_i\E X_i^\top
 \big\{\nabla P(y_a(t,x_i+dX_i))-\nabla P(y_i)\big\}.
\]
Set $x_{i,\lambda}=x_i+\lambda dX_i$. Integrating the derivative
of $\nabla P(y_a(t,x_{i,\lambda}))$ and using \eqref{T} gives
\begin{subequations}
\begin{equation}\label{stein}
 \E Y^\top\nabla P(y)=\beta d^2\sum_i\int_0^1
 \E D^2P(y_a(t,x_{i,\lambda}))[X_i,T(t,x_{i,\lambda})X_i]\,d\lambda .
\end{equation}
Set $T_{\rm del}=\sum_i\E\tr(\Sigma_iD^2P(y_i))$.
First replace the integrand in \eqref{stein} by
$D^2P(y_i)[X_i,X_i]$. By \eqref{tracechange} with $z=\lambda dX_i$,
the error before expectation is at most
$C(\delta+|a|)J_{y_i}(X_i)/h$. Since $\beta d^2\le1$,
\eqref{condtrace} at $y_i$ and \eqref{aggr} give
\begin{equation}\label{steinDel}
 \begin{aligned}
 \left|\E Y^\top\nabla P(y)-\beta d^2 T_{\rm del}\right|
 &\le C\frac{\delta+|a|}{h}\sum_i\E J_{y_i}(X_i)\\
 &\le C\frac{\delta+|a|}{h}\E\cJ(y).
 \end{aligned}
\end{equation}
Next move each trace from $y_i$ to $y$. The distance is at most
$4\delta$ in maximum norm, so \eqref{Pdiff} and \eqref{aggr} yield
\begin{equation}\label{steinFull}
 \left|T_{\rm del}-\E\dS P(y)\right|
 \le C\frac{\delta}{h}\sum_i\E\tr_{\Sigma_i}J_{y_i}
 \le C\frac{\delta}{h}\E\cJ(y).
\end{equation}
\end{subequations}
Multiplying \eqref{steinFull} by $\beta d^2=1-t$ and adding
\eqref{steinDel} proves \eqref{delete2}, since
$\dS P=\cI-\cK$ by \eqref{difference}. The constants in
\eqref{aggr}--\eqref{aggrH} and \eqref{steinDel}--\eqref{steinFull}
are uniform for $3|a|/h\le1/4$ and $8\delta\le h$.
\end{proof}

\subsection{Absorbing the large term}
\step{Choice of constants}
With $C_0$ as in Lemma~\ref{lem:delete}, choose $B_0$, $A$ and
$c_*$ in this order, subject to
\begin{equation}\label{choices}
 B_0\ge32 C_0,\qquad
 A\ge\max\{34B_0,8,4C_0(1+B_0)\},\qquad
 0<c_*\le\min\left\{\frac{\sqrt{2/\pi}}{A},\frac1{\sqrt{32\pi}}\right\}.
\end{equation}
The bound on $B_0$ in \eqref{choices} ensures $B_0/4\ge8C_0$.
By \eqref{scales}, the choice of $A$ implies $3|a|/h\le1/4$,
$34|a|L\le w$, $8\delta\le h$ and $C_0(\delta+|a|)/h\le1/4$.
The restriction on $c_*$ gives $w\le A c_*/g\le1$ by \eqref{width}
and ensures the partition estimate in Lemma~\ref{lem:weighted}.

\step{From the signed trace to a positive bound}
Let $0<t\le1/2$. By \eqref{T}, $\partial_s y=T\one$ has
coordinates in $[1/2,3/2]$. By \eqref{regdef}, \eqref{correct}
and \eqref{choices}, $\nm{y-x}_\infty\le33|a|L\le w$.
Thus \eqref{tubeassum} holds with $S=Y$.
Write $\overline{\cI}=\ip{\E\cI(y)}$, and similarly for $\cJ$ and
$\cI_\gamma$. Substituting $\cI-\cK=2\cI-\cJ$ into \eqref{delete2}
and averaging in $s$ gives
\begin{subequations}
\begin{equation}\label{signedJ}
 (1-t)\overline{\cJ}
 =2(1-t)\overline{\cI}-\ip{\E Y^\top\nabla P(y)}+e,\qquad
 |e|\le C_0\frac{\delta+|a|}{h}\overline{\cJ}.
\end{equation}
Apply \eqref{radial} with $V=Y$ and $\sigma=\sqrt t$. In particular,
\begin{equation}\label{radY}
 \left|\ip{\E Y^\top\nabla P(y)}\right|
 \le\ip{\E|Y^\top\nabla P(y)|}\le C_{\rm rad}\frac{gL}{\sqrt t} .
\end{equation}
The constant $C_{\rm rad}$ is independent of $A,B_0$.
Insert \eqref{radY} into \eqref{signedJ}, use
$(\delta+|a|)/h\le(1+B_0)/A$ and collect the terms in $\overline{\cJ}$.
This gives
\[
 \left(1-t-C_0\frac{1+B_0}{A}\right)\overline{\cJ}
 \le 2(1-t)\overline{\cI}+C_{\rm rad}\frac{gL}{\sqrt t}.
\]
By \eqref{choices} and $t\le1/2$, the coefficient of $\overline{\cJ}$
is at least $1/2-1/4=1/4$. Since $2(1-t)\le2$, we obtain
\begin{equation}\label{absorb}
 \overline{\cJ}\le 8\overline{\cI}+4C_{\rm rad}gL/\sqrt t .
\end{equation}
\end{subequations}

\step{Using the sign}
Take $a=\pm B_0\delta$. Trace the lower bound in \eqref{gain}
against $\Sigma$, multiply by $1/2$ and average. Since
$(1+|a|/h)^{-1}\ge1/2$, the signed trace in \eqref{delete1}
contributes at least $|a|\overline{\cI_\gamma}/4$.
Using \eqref{delete1} and then \eqref{absorb} yields
\begin{align}
 \operatorname{sgn}(a)\frac{d}{dt}\ip{m_a(t,s)}
 &\ge \delta\left(\tfrac{B_0}{4}\overline{\cI_\gamma}
                         - C_0\overline{\cJ}\right)\nonumber\\
 &\ge \delta\left(\tfrac{B_0}{4}-8C_0\right)\overline{\cI_\gamma}
       -8C_0\delta\big(\overline{\cI}-\overline{\cI_\gamma}\big)
       -4C_0C_{\rm rad}\delta gL/\sqrt t\nonumber\\
 &\ge -C\delta\left\{\ip{\E(\cI-\cI_\gamma)(y)}+gL/\sqrt t\right\} .\label{paid}
\end{align}
The last inequality in \eqref{paid} uses $B_0/4-8C_0\ge0$ from
\eqref{choices} and $\cI_\gamma\ge0$ from \eqref{defIg}. The difference
$\cI-\cI_\gamma$ measures the loss from regularizing the logarithm.

\begin{proposition}[Comparison on a time interval]\label{prop:compare}
Let $[t_0,t_1]\subset[0,1/2]$ and let $M$ be a fixed upper bound on
$p_j$ over this interval. If, for both $a=\pm B_0\delta$,
\begin{equation}\label{floorreq}
 \int_{t_0}^{t_1}\ip{\E(\cI-\cI_\gamma)(y)}\,dt\le C gL ,
\end{equation}
then
\begin{equation}\label{compare}
 |F(t_1)-F(t_0)|\le C\delta gL .
\end{equation}
\end{proposition}
\begin{proof}
Put $\bar m_a(t)=\ip{m_a(t,s)}$. By \eqref{bracket}, for $|s|\le w$,
\[
 \E f_t(Y-b+(s-w)\one)\le m_a(t,s)
 \le \E f_t(Y-b+(s+w)\one).
\]
For $|s|\le w$ both $s-w$ and $s+w$ lie in $[-2w,2w]$.
Applying \eqref{end} at these shifts and averaging gives
\begin{equation}\label{endV}
 |\bar m_a(t)-F(t)|\le Cgw,\qquad t\in\{t_0,t_1\}.
\end{equation}
Integrating \eqref{paid} and using \eqref{floorreq} and
$\int_0^{1/2}t^{-1/2}\,dt=\sqrt2$ gives
\begin{equation}\label{timeV}
 \operatorname{sgn}(a)\big\{\bar m_a(t_0)-\bar m_a(t_1)\big\}
 \le C\delta gL .
\end{equation}
When $0=t_0<t_1$, integrate from $\varepsilon\in(0,t_1)$ and use continuity
of $\bar m_a$ at zero to obtain \eqref{timeV}. The estimate
\eqref{endV} applies directly at zero, including for sums with atoms.
Combining \eqref{endV} and \eqref{timeV} for both signs of $a$ yields
$|F(t_1)-F(t_0)|\le 2Cgw+C\delta gL$. This proves \eqref{compare}
by \eqref{scales}, since $A$ is fixed.
\end{proof}

\section{Completing the comparison}\label{sec:floor}

\subsection{How to choose the regularization}
A small $\gamma$ helps \eqref{floorreq}, but $\log(M/\gamma)$ must
remain of order $L$ so that the correction moves the thresholds by
at most $w$. We use two bounds on $p_j$. The logistic bound $1/h$
works at $t=0$, whereas the Gaussian bound $1/\sqrt t$ improves as
$t$ increases. Keeping $M$ fixed on each interval avoids taking a
time derivative of the regularization itself.

With $N=m^4$ and $\gamma=M N^{-8}$ as in \eqref{regdef}, set
\begin{equation}\label{split}
 \lambda=N^{-2},\qquad \mu=h^2N^2 .
\end{equation}
On the two intervals with $t\le1/2$ where we use $V_a$, both
signs of $a$ enter \eqref{compare}. By \eqref{split}, the gap
$\mu< t<\lambda$ occurs exactly when $h<N^{-2}=m^{-8}$.
\begin{center}
\renewcommand{\arraystretch}{1.25}
\begin{tabular}{@{}lll@{}}
\toprule
Time interval & Test function & Estimate used\\
\midrule
$[0,\min(\mu,\lambda)]$ & $V_{\pm B_0\delta}$ with $M=1/h$ &
   Proposition~\ref{prop:compare} and Lemma~\ref{lem:loss}\\
$[\mu,\lambda]$ if $\mu<\lambda$ & $f_t$ &
   Proposition~\ref{prop:middle}\\
$[\lambda,1/2]$ & $V_{\pm B_0\delta}$ with $M=N$ &
   Proposition~\ref{prop:compare} and Lemma~\ref{lem:loss}\\
$[1/2,1]$ & $f_t$ & Lemma~\ref{lem:last}\\
\bottomrule
\end{tabular}
\end{center}
Each estimate compares the exit probability \eqref{exitprob} at two
endpoints. We can therefore change test functions at the breakpoints
and add the bounds.

\begin{lemma}[A Gaussian score bound]\label{lem:score}
Let $t>0$, $\sigma=\sqrt t$, and $s_j=U^\top\nabla\log p_j(t,y)$.
For every $y$, writing $p_j=p_j(t,y)$, we have
\begin{equation}\label{gaussscore}
 p_j\le \frac{1}{\sqrt{2\pi}\,\sigma},\qquad
 |s_j|^2\le\frac{C}{t}\big(1+\log(M/p_j)\big)
 \quad\text{if } M\ge 1/\sigma .
\end{equation}
\end{lemma}
\begin{proof}
Write $\varphi_d$ for the standard Gaussian density on $\R^d$.
The derivative $w_j$ has a one-dimensional envelope,
\begin{equation}\label{densityenv}
 w_j(z)\le k_h(z_j),\qquad
 k_h(v)=\frac{e^{v/h}}{h(1+e^{v/h})^2},\qquad
 \int_\R k_h(v)\,dv=1 .
\end{equation}
The integral in \eqref{densityenv} equals one since
$k_h(v)$ is the derivative of $(1+e^{-v/h})^{-1}$.
The density of $y_j+\sigma u_j^\top G$ is bounded by
$1/(\sqrt{2\pi}\,\sigma)$. Integrating \eqref{densityenv} against
this density gives the first inequality in \eqref{gaussscore}.

Now fix a unit vector $u\in\R^r$. Multiplication of Gaussian measure
by $e^{(u^\top G)^2/4}$ changes only its component along $u$.
Indeed $e^{v^2/4}\varphi_1(v)=\sqrt2\,(4\pi)^{-1/2}e^{-v^2/4}$.
Thus, for $\widetilde G\sim N(0,I_r+uu^\top)$,
\begin{equation}\label{gausTilt}
 \E_G w_j(y+\sigma UG)e^{(u^\top G)^2/4}
 =\sqrt2\,\E w_j(y+\sigma U\widetilde G)
 \le\frac{\sqrt2}{\sqrt{2\pi}\,\sigma}.
\end{equation}
For the inequality in \eqref{gausTilt}, apply \eqref{densityenv} with
$\Var(u_j^\top\widetilde G)=1+(u_j^\top u)^2\ge1$.

Finally introduce the probability measure
$d\nu(z)=w_j(y+\sigma Uz)\varphi_r(z)\,dz/p_j$.
Gaussian integration by parts in each coordinate gives
$\E_\nu z=\sigma U^\top\nabla p_j/p_j=\sigma s_j$.
When $s_j\ne0$ choose $u=s_j/|s_j|$. Jensen's inequality for the
convex function $v\mapsto e^{v^2/4}$ and \eqref{gausTilt} yield
\[
 e^{t|s_j|^2/4}
 =\exp\big((\E_\nu u^\top z)^2/4\big)
 \le \E_\nu e^{(u^\top z)^2/4}
 \le \frac{C}{\sigma p_j}\le\frac{CM}{p_j}.
\]
Taking logarithms gives \eqref{gaussscore}, which also holds for $s_j=0$.
\end{proof}

\begin{lemma}[Cost of regularization]\label{lem:loss}
Condition \eqref{floorreq} holds with $M=1/h$ on
$[0,\min(\mu,\lambda)]$ and with $M=N$ on $[\lambda,1/2]$.
\end{lemma}
\begin{proof}
For $s_j=U^\top\nabla\log p_j(t,y)$, including at $t=0$, the
$j$th row of $HU$ equals $p_j s_j^\top$. Taking traces in
\eqref{forms} and \eqref{defIg} gives $\cI=\sum_jp_j|s_j|^2$ and
$\cI_\gamma=\sum_j p_j^2|s_j|^2/(p_j+\gamma)$. Subtraction gives
\begin{equation}\label{floorid}
 \cI-\cI_\gamma=\sum_j \frac{\gamma p_j}{p_j+\gamma}|s_j|^2.
\end{equation}

\step{Near zero}
Here $p_j\le1/h$ and $|s_j|\le3/h$ by \eqref{basic} and
$\nm{Uu}_\infty\le|u|$. We claim that uniformly for $|s|\le w$,
$t\le1/2$, and $y=y_a(t,Y-b+s\one)$,
\begin{equation}\label{rootp}
 \E\sqrt{p_j(t,y)}\le C h^{-1/2}g L(h+\sqrt t).
\end{equation}
By \eqref{densityenv}, $w_j(z)\le h^{-1}e^{-|z_j|/h}$. By
\eqref{correct}, \eqref{regdef} and \eqref{choices},
$|y_j-((Y)_j-b_j)|\le2w$. Put $u=(|(Y)_j-b_j|-2w)_+$.
On $|\sqrt t\,u_j^\top G|\le u/2$ the logistic bound gives
$h^{-1}e^{-u/(2h)}$. On its complement use $1/h$ and the Gaussian
tail bound. For $t>0$ we obtain
\[
 p_j(t,y)\le h^{-1}\big(e^{-u/(2h)}+2e^{-u^2/(8t)}\big).
\]
Take square roots. Completing the square gives
$e^{-x^2/16}\le e^{1/16}e^{-x/8}$ for $x\ge0$. With
$x=u/\sqrt t$ this yields
\begin{equation}\label{band}
 \sqrt{p_j(t,y)}\le Ch^{-1/2}
 \big(e^{-u/(4h)}+e^{-u/(8\sqrt t)}\big)
 \le Ch^{-1/2}e^{-u/(8b_t)},\qquad b_t=h+\sqrt t .
\end{equation}
At $t=0$, the envelope in \eqref{densityenv} gives the final
bound in \eqref{band} directly. On $| (Y)_j-b_j|\le2w$ use $u=0$.
On either side use $kb_t\le u<(k+1)b_t$, $k\ge0$. Applying
\eqref{shell} to each interval in \eqref{band} gives
\begin{align*}
 h^{1/2}\E\sqrt{p_j(t,y)}
 &\le Cg(4w+\delta)
   + Cg\sum_{k=0}^\infty e^{-ck}(b_t+\delta)\\
 &\le CgL(h+\sqrt t),
\end{align*}
as $w=hL$ and $\delta\le h$. This proves \eqref{rootp}.

On $[0,\min(\mu,\lambda)]$, \eqref{split} gives $\sqrt t\le hN$.
Use $\gamma p_j/(p_j+\gamma)\le\sqrt{\gamma p_j}$ in \eqref{floorid}
and $\gamma=h^{-1}N^{-8}$ from \eqref{regdef}. By \eqref{rootp} and
$|s_j|\le3/h$, the integral in \eqref{floorreq} is at most
\[
 C m h^{-2}
 \underbrace{h^{-1/2}N^{-4}}_{\sqrt\gamma}
 \underbrace{h^{-1/2}gL\,hN}_{\text{bound in \eqref{rootp}}}
 \underbrace{h^2N^2}_{\text{length bound}}
 = CgL\,m/N\le CgL .
\]

\step{Away from zero}
On $[\lambda,1/2]$ take $M=N$. By \eqref{split},
$1/\sqrt t\le N$, so \eqref{gaussscore} applies. For $0<p\le M$,
$\min(\gamma,p)(1+\log(M/p))\le\gamma(1+\log(M/\gamma))$, since
$p\mapsto p(1+\log(M/p))$ increases on $(0,M]$ and
$p\mapsto 1+\log(M/p)$ decreases there.
Since $\gamma p/(p+\gamma)\le\min(\gamma,p)$, \eqref{floorid}
and \eqref{gaussscore} give $\cI-\cI_\gamma\le Cm\gamma L/t$.
By \eqref{regdef}, $\gamma=N^{-7}$. Hence \eqref{floorreq} follows from
\[
 CmN^{-7}L\int_\lambda^{1/2}\frac{dt}{t}
 \le 2CmN^{-7}L\log N\le CgL .
\]
The last step uses $N=m^4$ and $g\ge\sqrt{2/\pi}$.
\end{proof}

\subsection{The rest of the interpolation}
After time $1/2$ the Gaussian convolution itself controls the
derivatives. We can set $a=0$.

\begin{lemma}[Last half of the path]\label{lem:last}
We have $|F(1)-F(1/2)|\le C\delta g L$.
\end{lemma}
\begin{proof}
Take $a=0$ and $1/2\le t\le1$. Then $y=x$ and $T=\Id$ by
\eqref{correct} and \eqref{T}. The trace in \eqref{delete1} vanishes,
so it suffices to bound $\ip{\E\cJ(t,x)}$ by $CgL$.
Write $\sigma=\sqrt t$ for the full Gaussian scale and
$\sigma_0=\sqrt{t/2}$ for the scale of each half. With an independent
copy $Z'$ of $Z$, put $x'=x+\sigma_0 Z'$. Splitting the convolution gives
\begin{equation}\label{halfsmooth}
 P(t,x)=\E_{Z'}P(t/2,x').
\end{equation}
The path $x'=Y+\sigma_0Z'-b+s\one$ satisfies \eqref{tubeassum}
with $S=Y+\sigma_0Z'$ and derivative $\one$. Applying the first
bound in \eqref{radial} at scale $\sigma_0$ to \eqref{halfsmooth}
gives $\ip{\E P(t,x)}\le Cg$.

For \eqref{gaussscore} in Lemma~\ref{lem:score} we use the full scale
$\sigma=\sqrt t$. Since $1/\sigma\le\sqrt2$, we may take $M=2$.
Writing $p_j=p_j(t,x)$ and $P=P(t,x)$, we use
$\cI=\sum_jp_j|s_j|^2$ from \eqref{forms} to get
\begin{equation}\label{Ihalf}
 \cI(t,x)\le C\Big(P+\sum_j p_j\log(2/p_j)\Big)
 \le C\big(P+P\log(2m/P)\big)\le C(1+LP).
\end{equation}
Indeed, with $q_j=p_j/P$ we have
$\sum_jp_j\log(2/p_j)=P\log(2/P)+P\sum_jq_j\log(1/q_j)$.
Jensen's inequality bounds the last sum by $\log m$, and
$P\log(1/P)\le1/e$. Averaging \eqref{Ihalf} and using
$g\ge\sqrt{2/\pi}$ gives $\ip{\E\cI(t,x)}\le CgL$.

For the signed trace write $Z'=UG'$ with $G'$ standard. Conditional
on $Y$ and at fixed $s$, put $P_*=P(t/2,\cdot)$. Gaussian
integration by parts gives
\begin{align*}
 \E_{G'} (Z')^\top\nabla P_*(x')
 &=\sum_\alpha \E_{G'}G'_\alpha D_{Ue_\alpha}P_*(x')\\
 &=\sigma_0\sum_\alpha \E_{G'}D_{Ue_\alpha}^2P_*(x')
 =\sigma_0\dS P(t,x).
\end{align*}
The last equality follows by differentiating \eqref{halfsmooth}
twice in $x$ and using $\Sigma=UU^\top$. Averaging over $Y$ and $s$ gives
\begin{equation}\label{halftrace}
 \ip{\E \dS P(t,x)}
   =\sigma_0^{-1}\ip{\E (Z')^\top\nabla P(t/2,x')}.
\end{equation}
Taking absolute values in \eqref{halftrace} and applying
\eqref{radial} at $\sigma_0$ with $V=Z'$ bounds the left side by
$\sigma_0^{-1}\ip{\E |(Z')^\top\nabla P(t/2,x')|}
\le CgL/\sigma_0^2\le4CgL$. Since $\cJ=2\cI-\dS P$ by \eqref{difference},
we conclude from \eqref{Ihalf} and \eqref{halftrace} that
\[
 \ip{\E\cJ(t,x)}
 \le 2\ip{\E\cI(t,x)}+\left|\ip{\E\dS P(t,x)}\right|
 \le CgL .
\]
Integrate \eqref{delete1} from $1/2$ to $1$. At both endpoints,
\eqref{end} incurs an error at most $Cgw=C A\delta gL$ by
\eqref{scales}, which proves the claim.
\end{proof}

The interval $\mu<t<\lambda$ occurs only when $h<m^{-8}$. Its
short length permits a direct Taylor estimate with polynomial
dependence on $m$.

\begin{proposition}\label{prop:middle}
If $\mu<\lambda$, then $|F(\lambda)-F(\mu)|\le C\delta gL$.
\end{proposition}
The proof in Appendix~\ref{sec:middle} uses the extra factor $t$ in
$(\beta d^3)'=-2t$ to cancel the cost $1/t$ of two Gaussian
derivatives. A pairwise estimate controls the fourth-order remainder.

\begin{proof}[Proof of Theorem~\ref{thm:main}]
Apply \eqref{compare} with the choices of $M$ in Lemma~\ref{lem:loss}.
The changes in $F$ on $[0,\min(\lambda,\mu)]$ and $[\lambda,1/2]$
are each at most $C\delta gL$.
If $\mu<\lambda$, Proposition~\ref{prop:middle} gives this bound for the intervening
interval. Lemma~\ref{lem:last} covers $[1/2,1]$. There are at most four contributions,
uniformly in all parameters. By \eqref{path}, $Y=W$ at $t=0$ and $Y=0$ at $t=1$. Substituting in
\eqref{exitprob} gives, for every $b$,
\[
 \left|\Prb\big(\max_j(W_j-b_j)>0\big)
       -\Prb\big(\max_j(Z_j-b_j)>0\big)\right|
 \le C\delta gL .
\]
Returning to the original coordinates gives \eqref{target} in the small-parameter
regime. For the complementary regime increase the absolute constant and use the bound
one. This proves the theorem.
\end{proof}

\section{Boundary estimates}\label{sec:boundary}
We now prove Lemmas~\ref{lem:shell} and \ref{lem:radial}.
The first argument combines comparison of Gaussian processes with
replacement of one summand. For the second we adapt the geometry of
Gaussian surface area \cite{CCK15,CCKN,CCKK,FKLZ,Nazarov}. The weight $\theta_{jk}\sin\theta_{jk}$ in \eqref{sector} also
appears in the matrix estimate of \cite[Supplement, Proposition~H.2,
p.~S18]{CCKK}. Here it arises from the random direction $V$.

\subsection{Two elementary comparisons}
For independent centered real $T_i$ with
$|T_i|\le b$ and $\sum_i\E T_i^2\le v$, Bernstein's inequality gives
\begin{equation}\label{bernstein}
 \Prb\left\{\left|\sum_iT_i\right|\ge \sqrt{2vx}+2bx\right\}
 \le 2e^{-x}\qquad (b,v,x>0).
\end{equation}
Indeed, for $0<\lambda<1/b$ the exponential series and
$\E|T_i|^k\le b^{k-2}\E T_i^2$ for $k\ge2$ give
\[
 \log\E e^{\lambda\sum_iT_i}\le\frac{\lambda^2 v}{2(1-\lambda b)}.
\]
At level $s>0$ take $\lambda=s/(v+bs)$ to get the upper tail
$\exp\{-s^2/(2(v+bs))\}$. Substituting $s=\sqrt{2vx}+2bx$ gives
$s^2\ge2x(v+bs)$. Apply the same argument to $-T_i$.

The second comparison is the finite Sudakov--Fernique inequality
\cite[Theorem~7.2.8]{Vershynin}. For centered Gaussian vectors
$A,B$ indexed by the same finite set of $d$ indices,
\begin{equation}\label{sudakov}
 \E(A_j-A_k)^2\le\E(B_j-B_k)^2\ \text{for all }j,k
 \quad\Longrightarrow\quad \E\max_j A_j\le\E\max_j B_j .
\end{equation}
To prove \eqref{sudakov}, take independent copies of $A,B$,
set $Z_u=\sqrt{1-u}\,A+\sqrt u\,B$ and
$H(z)=s^{-1}\log\sum_j e^{sz_j}$ for $s>0$. With $p_j=\partial_jH$
we have $D^2H=s(\diag(p)-pp^\top)$. Write
$\Gamma=\Cov(B)-\Cov(A)$. For $0<u<1$, Gaussian integration by parts
in the two independent vectors yields
\begin{align*}
 \frac{d}{du}\E H(Z_u)
 &=\tfrac12\E\tr(\Gamma D^2H(Z_u))\\
 &=\frac{s}{4}\E\sum_{j,k}p_j(Z_u)p_k(Z_u)
                   (\Gamma_{jj}+\Gamma_{kk}-2\Gamma_{jk})\ge0 .
\end{align*}
In the second line we used $\sum_kp_k=1$. The first line follows by
writing each vector as a linear image of independent normals as in
\eqref{heatdetail}. It holds also for singular covariances.
Continuity at the endpoints and
$0\le H(z)-\max_jz_j\le s^{-1}\log d$ prove the
comparison on letting $s\to\infty$.

\subsection{Concentration on intervals}
\begin{proof}[Proof of Lemma~\ref{lem:shell}]
\step{Replacing one row}
Enlarge $I$ to its closure and absorb its midpoint into the thresholds.
Write $V=\sum_i v_i$, $I=[-q,q]$ and $M(z)=\max_j(z_j-b_j)$ on the chosen subset.
Set $r_I=q+2b_*$ and clip $\psi(u)=1/2+u/(4r_I)$ to $[0,1]$.
At a maximizing index $j$ (breaking ties by the smallest index) put
$\Psi(z)=\psi(M(z))e_j$. The field $\Psi$ is monotone, since it selects
subgradients of the convex function $\int_0^{M(z)}\psi(u)\,du$.

Suppose $|M(z)|\le q$ and $\nm v_\infty\le2b_*$.
If $k$ maximizes at $z+v$ and $\Delta=M(z+v)-M(z)$, then
$v_j\le\Delta\le v_k$. Both arguments of $\psi$ lie in $[-r_I,r_I]$, so
\begin{equation}\label{repLower}
 v^\top(\Psi(z+v)-\Psi(z))
 =\psi(M(z+v))(v_k-v_j)+v_j\Delta/(4r_I)
 \ \ge\ v_j^2/(4r_I).
\end{equation}
For the inequality in \eqref{repLower}, use $\psi(M(z+v))\ge1/4$ and
$v_j(\Delta-v_j)\ge-r_I(v_k-v_j)$, since
$|v_j|\le2b_*\le r_I$ and $0\le\Delta-v_j\le v_k-v_j$.

Replace $v_i$ by an independent copy $v_i'$ to form $V^{(i)}$.
The two cross terms in the expansion of \eqref{repBoth} have mean zero because
$v_i'$ is independent of $V$ and $v_i$ is independent of $V^{(i)}$.
The two other terms have equal expectations by exchangeability. Thus
\begin{equation}\label{repBoth}
 \begin{aligned}
 \sum_i\E (v_i'-v_i)^\top(\Psi(V^{(i)})-\Psi(V))
 &=\sum_i\E\{(v_i')^\top\Psi(V^{(i)})+v_i^\top\Psi(V)\}\\
 &=2\E V^\top\Psi(V)\le2\E\nm V_\infty .
 \end{aligned}
\end{equation}
Condition on the original rows and let $j_*$ be the maximizing
index at $V$. This index is fixed for all $i$ in \eqref{repBoth}.
Writing $\sigma_{ij}^2=\E v_{ij}^2$ gives
\begin{equation}\label{repVar}
 \sum_i\E[(v'_{i j_*}-v_{i j_*})^2\mid (v_l)_l]
 =\sum_i(\sigma_{i j_*}^2+v_{i j_*}^2)
 \ge \min_j\sum_i \sigma_{ij}^2\ge c_1 .
\end{equation}
On $\{|M(V)|\le q\}$ apply \eqref{repLower} with $z=V$ and
$v=v_i'-v_i$ to each summand of \eqref{repBoth}. By \eqref{repVar}
the sum of their conditional expectations is at least $c_1/(4r_I)$
on this event. Off the event it is nonnegative by monotonicity.
Taking expectations and using the upper bound in \eqref{repBoth} gives
\begin{equation}\label{directshell}
 \Prb\{|M(V)|\le q\}
 \le 8(q+2b_*)\E\nm V_\infty/c_1 ,
\end{equation}
which gives \eqref{intrinsicinterval} since $|I|=2q$. The proof of
\eqref{directshell}
used only the row bound and the lower marginal variance bound.

\step{The Gaussian case}
Write $V=FG$ with columns $a_j$ of $F$. Approximate it by
$V_N=\sum_j\sum_{l=1}^N a_j\varepsilon_{jl}/\sqrt N$ using independent
signs. Then $\Cov(V_N)=\Cov(V)$, each summand has maximum norm at
most $b_N=\max_j\nm{a_j}_\infty/\sqrt N$, and $V_N$ converges in law to
$V$ by the scalar CLT and independence across $j$. Moreover
$\E|V_N|^2=\tr(FF^\top)$, so $\E\nm{V_N}_\infty\to\E\nm V_\infty$
by uniform integrability. For $\eta>0$, use the open interval
$(-q-\eta,q+\eta)$ and \eqref{directshell} with $b_N$ in place of
$b_*$. The portmanteau inequality gives
\[
 \Prb\{|M(V)|\le q\}
 \le\liminf_N\Prb\{|M(V_N)|<q+\eta\}
 \le 8(q+\eta)\E\nm V_\infty/c_1 .
\]
Send $\eta$ to zero. This argument proves the intrinsic bound
\begin{equation}\label{intrinsic}
 \Prb\{\max_j(V_j-b_j)\in I\}\le \frac4{c_1}\E\nm V_\infty\,|I|
\end{equation}
for every centered Gaussian vector with marginal variances at least
$c_1$. Under the additional domination $\Cov(V)\preceq C_1\Sigma$,
applying \eqref{sudakov} to the signed coordinates of $V$ and $\sqrt{C_1}Z$ gives
$\E\nm V_\infty\le\sqrt{C_1}g$, proving \eqref{maxcomparison} in this case.

\step{Controlling the expected maximum}
It remains to prove \eqref{maxcomparison} for bounded summands.
We now use the covariance domination for the first time in this case.
Write $V=\sum_i v_i$, and let $\varepsilon_i$ be independent random
signs and $N_i$ independent standard normals, all independent of the
summands. If $v'_i$ are independent copies, Jensen's inequality
conditional on $(v_i)$ followed by symmetry of $v_i-v_i'$ gives
\begin{equation}\label{symmproc}
\begin{aligned}
 \E\nm V_\infty
 &\le \E\nm{\sum_i(v_i-v'_i)}_\infty
 =\E\nm{\sum_i\varepsilon_i(v_i-v'_i)}_\infty\\
 &\le 2\E\nm{\sum_i\varepsilon_i v_i}_\infty
 \le \frac{2}{\E|N_1|}\E\nm{\sum_i N_i v_i}_\infty .
\end{aligned}
\end{equation}
For the last step of \eqref{symmproc}, multiply each sign by $|N_i|$ and use Jensen's
inequality in the magnitudes conditionally on the signs and rows.
The products $\varepsilon_i|N_i|$ are independent standard normals.

Include both signs among the labels of $V$ and $Z$.
For each pair of signed coordinates let $d_{jk}^2=\E(Z_j-Z_k)^2$, with signs included
in $Z$. With the same convention for $v_i$, put
$T_i=(v_{ij}-v_{ik})^2$. Covariance domination gives
$\sum_i\E T_i\le C_1d_{jk}^2$. Also $T_i\le4b_*^2$, so
$\sum_i\Var T_i\le4b_*^2\sum_i\E T_i\le 4C_1 b_*^2d_{jk}^2$.
For a fixed pair with $d_{jk}>0$ and $z>0$, \eqref{bernstein} applied to
$T_i-\E T_i$ therefore gives, except on an event of probability at most $2e^{-z}$,
\[
 \sum_i T_i\le C\{C_1 d_{jk}^2+b_*\sqrt{C_1}d_{jk}\sqrt z+b_*^2z\}
 \le C\{C_1 d_{jk}^2+b_*^2z\}.
\]
If $d_{jk}=0$ all the $T_i$ vanish. For $x\ge0$ take
$z=x+\log(8m^2)$ and use a union bound over at most $(2m)^2$
pairs. With probability at least $1-e^{-x}$ all pairs satisfy
\begin{equation}\label{signedincrements}
 \sum_i(v_{ij}-v_{ik})^2\le C\{C_1 d_{jk}^2+b_*^2(L+x)\}.
\end{equation}

Let $x_*$ be the least nonnegative $x$ for which
\eqref{signedincrements} holds for all pairs, so $\Prb(x_*>x)\le e^{-x}$. Conditional
on the rows, the left side of
\eqref{signedincrements} is the variance of the corresponding
increment of $\sum_i N_i v_i$. A Gaussian process with larger
increment variances is
\[
 C\sqrt{C_1}Z_j+C b_*\sqrt{L+x_*}\,G'_j
\]
on the signed labels. Here $Z$ and the independent standard normals
$G'_j$ are independent of one another and of the rows. For distinct labels the
increment variance
equals $C^2C_1d_{jk}^2+2C^2b_*^2(L+x_*)$. By \eqref{signedincrements},
the hypothesis of \eqref{sudakov} holds conditionally for $C$ large
enough. Thus \eqref{sudakov} and \eqref{width} bound the conditional
expected maximum by
$C\sqrt{C_1}g+Cb_*\sqrt{L+x_*}\sqrt L$. Since $\E x_*\le1$, integration
and Jensen's inequality give
$\E\sqrt{L+x_*}\le\sqrt{L+1}$. Substitution into \eqref{symmproc}
proves \eqref{maxcomparison}.
\end{proof}

\subsection{Keeping the direction inside the expectation}
A single large coordinate of $V$ could be correlated with the boundary
event in Lemma~\ref{lem:radial}. We separate the two by splitting the
random sum into independent parts.

\begin{lemma}[Weighted intervals]\label{lem:weighted}
In the two cases of Lemma~\ref{lem:radial}, set $\epsilon=\delta$
and $\epsilon=0$, respectively. There exists a random $\mathcal W\ge1$ such
that simultaneously for all $j,k$,
\begin{equation}\label{weight}
 |V_j|\le C(\mathcal W+\epsilon \mathcal W^2),\qquad
 |V_j+V_k|\le C(\sqrt{1+\rho_{jk}}\,\mathcal W+\epsilon \mathcal W^2).
\end{equation}
For any fixed thresholds $b_j$, any nonempty subset of coordinates
and any interval $I$,
\begin{equation}\label{wshell}
 \E \mathcal W^q\one_{\{\max_j(S_j-b_j)\in I\}}
 \le C gL^{q/2}(|I|+\epsilon),\qquad q=0,1,2 .
\end{equation}
\end{lemma}
\begin{proof}
In the first case partition the original rows into two fixed groups whose coordinate
variance totals are each at least $1/4$ in every coordinate. To see that such a
partition exists, let $a_i=\E X_{ij}^2$ for fixed
$j$. Then $\sum_i a_i=1$ and $\sum_i a_i^2\le\delta^2$.
Under independent fair assignment, the probability that the first
group receives a total outside $[1/4,3/4]$ is at most
$2\exp(-c/\delta^2)$. Indeed the centered contributions have size
at most $\delta^2/2$ and total variance at most $\delta^2/4$,
so \eqref{bernstein} with $x=c/\delta^2$ gives the threshold
$\sqrt{c/2}+c<1/4$ for $c=1/32$. Since $\log(4m)\le2L$,
\[
 \delta^2\log(4m)\le 2\delta^2 L
 \le \frac{2}{32\pi g^2L}\le\frac{1}{32}=c
\]
by the assumption of Lemma~\ref{lem:radial}. Thus the union bound over all coordinates is at
most $2m e^{-c/\delta^2}\le1/2$. Fix a successful partition before
drawing the observations and Bernoulli variables.

Write $S_1,S_2$ for the two partial sums of $Y$. By
\eqref{path} and \eqref{calib}, with $\mathcal G_l$ the $l$th group,
\begin{equation}\label{partvar}
 \Var((S_l)_j)=(1-t)\sum_{i\in\mathcal G_l}\E X_{ij}^2\ge1/8,\qquad
 \Var((S_l)_j+(S_l)_k)\le2(1-t)(1+\rho_{jk}).
\end{equation}
The second inequality follows by adding the independent contribution
of the other group. In a single coordinate the
individual terms have size at most $2\delta$, and in a pair at most
$4\delta$. In view of \eqref{partvar}, apply \eqref{bernstein} with
$(v,b)=(1,2\delta)$ for a coordinate and
$(v,b)=(2(1+\rho_{jk}),4\delta)$ for a pair. A zero variance
gives a zero sum. Put $z=x+\log(4m^2)$, $x\ge0$.
The failure probability for each fixed group is at most
$2(m+m^2)e^{-z}\le e^{-x}$. Consequently, with that exception,
\begin{equation}\label{Wtails}
 \begin{aligned}
 |(S_l)_j|&\le C\{\sqrt z+\delta z\},\\
 |(S_l)_j+(S_l)_k|&\le C\{\sqrt{1+\rho_{jk}}\sqrt z+\delta z\}
 \qquad\text{for all }j,k .
 \end{aligned}
\end{equation}
Take $\mathcal W_l$ to be the least number at least one making \eqref{weight}
hold for $V=S_l$ with a fixed sufficiently large absolute constant.
It is a measurable function of $S_l$ alone. By \eqref{Wtails} and
$z\le C(L+x)$, $\Prb(\mathcal W_l>C\sqrt{L+x})\le e^{-x}$.
Integrating this tail yields
\begin{equation}\label{Wmoment}
 \E \mathcal W_l^2
 =\int_0^\infty\Prb(\mathcal W_l^2>u)\,du
 \le C^2 L+C^2\int_0^\infty e^{-x}\,dx\le C' L .
\end{equation}
Cauchy--Schwarz gives $\E \mathcal W_l\le C\sqrt L$, and the zeroth moment
is one. Taking the larger of $\mathcal W_1,\mathcal W_2$
gives \eqref{weight} for $V$ after doubling the constant.

For the interval bound, denote its event by $E$. Given $S_1$, this
is the event that the maximum of $S_2$ with thresholds $b_j-(S_1)_j$
lies in $I$. We have $\Cov(S_2)\preceq\Cov(Y)\preceq\Sigma$,
and the marginal variances are at least $1/8$ by \eqref{partvar}.
Thus \eqref{shell} with row bound $2\delta$ gives
\begin{equation}\label{Wsplit}
 \E[\mathcal W_1^q\one_E]=\E[\mathcal W_1^q\Prb(E\mid S_1)]
 \le Cg(|I|+\delta)\E \mathcal W_1^q .
\end{equation}
Adding \eqref{Wsplit} to its counterpart with the groups
interchanged, and using $\mathcal W^q\le \mathcal W_1^q+\mathcal W_2^q$
and \eqref{Wmoment}, gives \eqref{wshell}.

In the second case split $Z'$ into two independent Gaussian parts
with covariance $\Sigma/2$, say $Z'=Z'_1+Z'_2$. For the weights,
the coordinate and pair-sum variances of each $Z'_l$ are $1/2$ and
$1+\rho_{jk}$. The Gaussian tail bound gives \eqref{Wtails} with
$S_l=Z'_l$ and no $\delta z$ terms. Thus \eqref{Wmoment} and
\eqref{weight} hold with $\epsilon=0$. Conditional on $Y,Z'_1$, the
independent term $\sqrt{t/2}\,Z'_2$ has covariance $t\Sigma/4$
and marginal variances at least $1/8$. The Gaussian version of
\eqref{shell} therefore gives $Cg|I|$, uniformly in the conditioned
variables. Applying \eqref{Wsplit} with this conditional bound to
each part and using \eqref{Wmoment} proves \eqref{wshell}.
\end{proof}

\subsection{From derivatives to intersections of faces}
\begin{proof}[Proof of Lemma~\ref{lem:radial}]
Use the independent splitting of Lemma~\ref{lem:weighted}. In the
Gaussian case we may generate $Z'$ as $Z'_1+Z'_2$ at the outset.
The variables $G,\tau$ used below are independent of this entire
construction, including the weight $\mathcal W$.
For this section use $f=f_{\sigma^2}$, $0<\sigma\le1$, and set
\[
 p_j=\partial_j f,\qquad P=\sum_j p_j,\qquad H=D^2 f .
\]
The unconvolved weights $w_j$ are defined in \eqref{smooth}.

\step{Averaging along the path}
For any fixed translation $z\in\R^m$,
\begin{equation}\label{weightP}
 \left\langle \E \mathcal W^q\sum_j w_j(y+z)\right\rangle\le CgL^{q/2},\qquad q=0,1,2.
\end{equation}
Indeed $w_j\ge0$ and $\partial_s y_j\ge1/2$, so at each realization
\begin{equation}\label{pathavg}
 \begin{aligned}
 \frac{1}{2w}\int_{-w}^w\sum_j w_j(y(s)+z)\,ds
 &\le \frac{f_0(y(w)+z)-f_0(y(-w)+z)}{w}\\
 &\le \frac{f_0(S-b+z+2w\one)-f_0(S-b+z-2w\one)}{w}.
 \end{aligned}
\end{equation}
For the first inequality in \eqref{pathavg}, use the chain rule for
absolutely continuous paths and $\partial_s y_j\ge1/2$ in
\eqref{tubeassum}. For the second use the displacement bound in
\eqref{tubeassum} and monotonicity. By \eqref{exp} the final numerator
in \eqref{pathavg} is the probability, over $\tau$ alone, of
\[
 -2w<\max_j(S_j-b_j+z_j-\tau_j)\le 2w .
\]
For each fixed $\tau$ the thresholds are now deterministic. Multiply
by $\mathcal W^q$, take expectations, and use \eqref{wshell} to bound
\eqref{weightP} by $CgL^{q/2}(4w+\epsilon)/w\le CgL^{q/2}$.
Integrating \eqref{weightP} over the independent $z=\sigma UG$
and taking $q=0$ proves the first bound in \eqref{radial}.

\step{One face or two}
For $j\ne k$ write
\begin{equation}\label{mixedface}
 \omega_{jk}(y)=-H_{jk}(y)
 =\frac{2}{h^2}\E_G(\pi_0\pi_j\pi_k)(y+\sigma UG).
\end{equation}
Use $H_{jk}=-\omega_{jk}$ from \eqref{mixedface} for $j\ne k$ and
$\rho_{jj}=1$. Gaussian integration by parts along $u_j$ then gives
\begin{align}
 \partial_j P(y)=D_{\one}p_j(y)
 &=D_{\Sigma e_j}p_j(y)-\sum_{k\ne j}(1-\rho_{jk})\omega_{jk}(y),\nonumber\\
 D_{\Sigma e_j}p_j(y)&=\sigma^{-1}\E_G[(u_j^\top G)w_j(y+\sigma UG)].\label{raddecomp}
\end{align}
We used $\Sigma e_j=Uu_j$ to take the derivative along a direction
in the range of $U$. Multiply \eqref{raddecomp} by $V_j$ and
combine the $(j,k)$ and $(k,j)$ terms before taking absolute values. Thus
\[
 V^\top\nabla P(y)=\sum_jV_jD_{\Sigma e_j}p_j(y)
 -\sum_{j<k}(V_j+V_k)(1-\rho_{jk})\omega_{jk}(y).
\]
For fixed $s$ and fixed $\mathcal F_t$-measurable $y,V$, the
positivity in \eqref{smooth} and \eqref{mixedface} yields the pointwise bound
\begin{equation}\label{absinside}
 \begin{aligned}
 |V^\top\nabla P(y)|
 &\le \sigma^{-1}\E_G\sum_j |V_j|\,|u_j^\top G|\,w_j(y+\sigma UG)\\
 &\quad+\sum_{j<k}|V_j+V_k|(1-\rho_{jk})\omega_{jk}(y).
 \end{aligned}
\end{equation}
The factor $|V_j+V_k|$ retains the gain in \eqref{weight} when
$\rho_{jk}$ is close to $-1$. Both terms on the right of
\eqref{absinside} are nonnegative, so Tonelli's theorem applies.

For the first term in \eqref{absinside}, fix $G$ so that
$z=\sigma UG$ is a deterministic translation. By \eqref{weight}
and \eqref{weightP} with $q=1,2$, its average is bounded by
\begin{equation}\label{firstface}
 \begin{aligned}
 &\frac C\sigma\E_G\!\left[\nm{UG}_\infty
 \left\langle\E(\mathcal W+\epsilon \mathcal W^2)\sum_j w_j(y+\sigma
UG)\right\rangle\right]\\
 &\hspace{16mm}\le \frac{Cg}{\sigma}(\sqrt L+\epsilon L)\E\nm{UG}_\infty
 \le CgL/\sigma ,
 \end{aligned}
\end{equation}
since $g\le C\sqrt L$ by \eqref{width} and
$\epsilon gL\le1/\sqrt{32\pi}$. For the second term in
\eqref{absinside}, first estimate the contribution of
$\epsilon\mathcal W^2$ in \eqref{weight}. At
each point $2\sum_{j<k}\pi_j\pi_k\le(\sum_j\pi_j)^2\le\sum_j\pi_j$.
Multiplying by $\pi_0/h^2$ and convolving gives
$\sum_{j<k} \omega_{jk}\le P/h$ by \eqref{mixedface}.
Since $1-\rho_{jk}\le2$, applying \eqref{weightP} with $q=2$ and
averaging over $G$ bounds this contribution by
\begin{equation}\label{twoerror}
  C\epsilon h^{-1}\ip{\E \mathcal W^2P(\sigma^2,y)}
   \le CgL\epsilon/h\le CgL/\sigma ,
\end{equation}
where $\epsilon\le h$ and $\sigma\le1$.
The remaining weight contains precisely the needed angular factor,
\begin{equation}\label{anglegeom}
 (1-\rho_{jk})\sqrt{1+\rho_{jk}}
 =\sqrt{1-\rho_{jk}}\sin\theta_{jk}
 \le C\theta_{jk}\sin\theta_{jk},
 \qquad \theta_{jk}=\arccos\rho_{jk}.
\end{equation}
By \eqref{absinside}, \eqref{firstface}, \eqref{twoerror} and
\eqref{anglegeom}, the second bound in \eqref{radial} follows once we prove
\begin{equation}\label{sector}
 \left\langle \E \mathcal W\sum_{j<k}\theta_{jk}\sin\theta_{jk}\,\omega_{jk}(y)\right\rangle
 \le CgL/\sigma .
\end{equation}

\step{A formula for a ridge}
For fixed $y,\tau$ form the polyhedron
$K=\{z\in\R^r:y_j+\sigma u_j^\top z\le\tau_j,\ j\le m\}$.
Let $F_{jk}$ be the portion of the two equality planes lying in $K$.
Write $\varphi_r$ for the standard Gaussian density and $dS_{r-2}$ for Euclidean
measure on their intersection. For $0<\theta_{jk}<\pi$,
\begin{equation}\label{ridge}
 \omega_{jk}(y)=
 \frac{1}{\sigma^2\sin\theta_{jk}}\,
 \E_\tau\int_{F_{jk}}\varphi_r(z)\,dS_{r-2}(z).
\end{equation}
This is the two-face formula of \cite[Supplement, (H.19), p.~S15]{CCKK}
averaged over the logistic thresholds. To derive it, write
$C(y)=1-f(y)=\E_G\pi_0(y+\sigma UG)$.
Since $\omega_{jk}=\partial_j\partial_k C$, use the difference
\begin{equation}\label{ridgeDiff}
 \frac{C(y+\alpha e_j+\beta e_k)-C(y+\alpha e_j)
             -C(y+\beta e_k)+C(y)}{\alpha\beta},
 \qquad \alpha,\beta>0 .
\end{equation}
By \eqref{exp}, the numerator in \eqref{ridgeDiff} is the
$\tau$-average of the Gaussian probability of the remaining
inequalities together with both strips
\begin{equation}\label{strips}
 d_j-\alpha<\sigma u_j^\top G\le d_j,\qquad
 d_k-\beta <\sigma u_k^\top G\le d_k,\qquad d_i=\tau_i-y_i .
\end{equation}
Use an orthonormal basis of $E=\operatorname{span}(u_j,u_k)$
whose first vector is $u_j$ and whose second is
$(u_k-\rho_{jk}u_j)/\sin\theta_{jk}$. In this basis the matrix of
$z\mapsto(\sigma u_j^\top z,\sigma u_k^\top z)$ on $E$ is
\begin{equation}\label{plane}
 \sigma\begin{pmatrix}1&0\\\rho_{jk}&\sin\theta_{jk}\end{pmatrix}.
\end{equation}
Let $z_E(v)$ denote the inverse image of $v\in\R^2$ in $E$.
The determinant in \eqref{plane} is $\sigma^2\sin\theta_{jk}$.
Thus \eqref{ridgeDiff} equals the $\tau$-expectation of the
average over the rectangle in \eqref{strips} of the function
\begin{equation}\label{slice}
 \frac{1}{\sigma^2\sin\theta_{jk}}
 \int_{E^\perp}\!\varphi_r(z_E(v)+z')
 \prod_{i\ne j,k}\one_{\{\sigma u_i^\top(z_E(v)+z')\le d_i\}}\,dz'.
\end{equation}
For each $i\ne j,k$ with $u_i\notin E$, equality at $v=(d_j,d_k)$
holds on a hyperplane of measure zero in $E^\perp$. If $u_i\in E$,
equality requires one specific linear relation among $d_i,d_j,d_k$.
It has probability zero because $\tau$ has a joint density, as seen
by conditioning on $E_0$. These statements hold simultaneously for
all triples. When $r=2$, the integral on $E^\perp=\{0\}$ is evaluation
at zero, and the second case applies to every remaining normal.

By orthogonality, the density in \eqref{slice} is bounded by
$(2\pi)^{-r/2}\exp(-|z'|^2/2)$. Dominated convergence in $z'$ gives
continuity of \eqref{slice} at $(d_j,d_k)$ for almost every $\tau$.
Consequently the rectangle average converges to this value as
$\alpha,\beta\downarrow0$. Integrating the same majorant shows
that the average is at most $1/(2\pi\sigma^2\sin\theta_{jk})$ for
every $\tau$. A second application of dominated convergence passes
the limit through $\E_\tau$ in \eqref{ridgeDiff}. At $v=(d_j,d_k)$
the allowed $z'$ in \eqref{slice} parametrize $F_{jk}$ by translation,
with unit Jacobian. This proves \eqref{ridge}.
Parallel and antiparallel pairs already have zero coefficient in
\eqref{sector}. In particular, if $r=1$ there is no pair left to bound.

\step{Disjoint normal sectors}
The sine in \eqref{sector} cancels the Jacobian in \eqref{ridge}.
To account for the angle, we use the truncated normal cones in
\cite[Supplement, proof of Lemma~H.1, pp.~S12--S14]{CCKK}.
Here the cones are the two-dimensional sectors in Figure~\ref{fig:sector}.
We carry the random weight $\mathcal W$ through the averaging step.
Define
\begin{equation}\label{projection}
 \Lambda(z)=1+\max_{j<k}\nm{\operatorname{Proj}_{\operatorname{span}(u_j,u_k)}z}_2 ,
 \qquad \E \Lambda(G)\le C\sqrt L .
\end{equation}
Each projected norm is stochastically dominated by the norm of a
standard two-dimensional Gaussian. Thus for $u\ge0$,
$\Prb\{\Lambda(G)>1+u\}\le\min(1,m^2e^{-u^2/2})$. Integrate up to
$2\sqrt L$ using the bound one and above it using the Gaussian tail.
This proves the expectation bound in \eqref{projection}. Each projection has operator norm
at most one, so $\Lambda$ is 1-Lipschitz.

\begin{figure}[htbp]
\centering
\begin{tikzpicture}[scale=1.15,>=stealth,font=\small]
 \fill[black!8] (-2.65,1.65)--(-2.65,-1.65)--(0,0)--cycle;
 \draw[semithick] (-2.65,1.65)--(0,0)--(-2.65,-1.65);
 \node at (-1.75,0) {$K$};
 \node at (-1.66,1.62) {face $j$};
 \node at (-1.66,-1.62) {face $k$};
 \fill[link!12] (0,0)--(-58.09:1.92) arc(-58.09:58.09:1.92)--cycle;
 \draw[thick,link] (-58.09:1.92) arc(-58.09:58.09:1.92);
 \draw[->,link,semithick] (0,0)--(58.09:2.12) node[above] {$u_j$};
 \draw[->,link,semithick] (0,0)--(-58.09:2.12) node[below] {$u_k$};
 \draw[link] (-58.09:.54) arc(-58.09:58.09:.54);
 \draw[->,semithick] (0,0)--(19:1.54);
 \fill (19:1.54) circle (1.4pt);
 \node at (1.20,.89) {$z+v$};
 \node[link] at (.97,-.31) {$\theta_{jk}$};
 \fill (0,0) circle (1.6pt) node[left=6pt] {$z$};
\end{tikzpicture}
\caption{A section perpendicular to a ridge. All points in the shaded
sector on the right project onto $z$. Its area is proportional to
$\theta_{jk}$, the angle between the two outward normals.}
\label{fig:sector}
\end{figure}
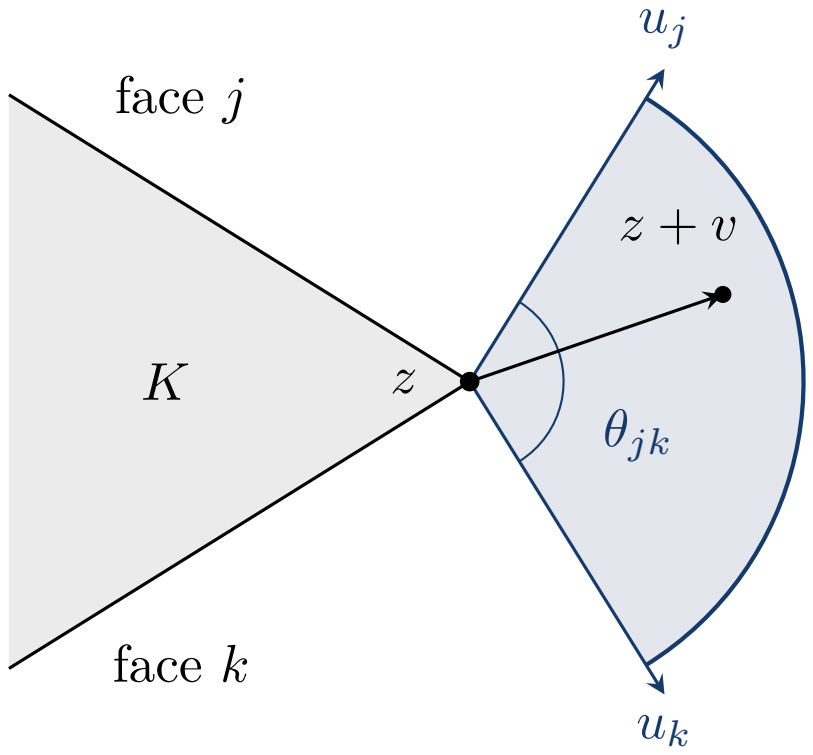

At a point $z$ with exactly the two active constraints, add vectors
$v$ in the open positive cone of $u_j,u_k$ with $0<|v|\le1/(4\Lambda(z))$.
Denote this sector of vectors by $C_{jk}(z)$. For $z'\in K$ both
active normals have nonpositive inner product with $z'-z$. Hence
\begin{equation}\label{nearest}
 |z+v-z'|^2
 =|v|^2+|z-z'|^2-2v^\top(z'-z)
 \ge |v|^2+|z-z'|^2 .
\end{equation}
By \eqref{nearest}, $z$ is the unique nearest point of $K$ to $z+v$. If two
representations $z+v=\tilde z+\tilde v$ occur, projection gives
$z=\tilde z$. Exactly two constraints are active there, so the
unordered pairs coincide, and subtraction gives $v=\tilde v$.
This proves injectivity within each sector construction and
disjointness across different ridges. For a fixed pair, the ridge
is in a translate of $E^\perp$ and the sector lies in $E$, so the map
$(z,v)\mapsto z+v$ has unit Jacobian for the product of ridge measure
and planar area. Also
\begin{equation}\label{densSector}
 |z^\top v|\le|\operatorname{Proj}_E z|\,|v|\le\tfrac14,\qquad
 \frac{\varphi_r(z+v)}{\varphi_r(z)}
   =e^{-z^\top v-|v|^2/2}\ge e^{-1/4-1/32}.
\end{equation}
By Lipschitz continuity $|\Lambda(z+v)-\Lambda(z)|\le1/4$, whence
$\Lambda(z+v)\asymp \Lambda(z)$ since $\Lambda\ge1$. For $Q(z')=\max_j(y_j+\sigma
u_j^\top z'-\tau_j)$,
\begin{equation}\label{Qsector}
 0<Q(z+v)\le C\sigma/\Lambda(z+v).
\end{equation}
For the lower bound in \eqref{Qsector}, at least one active normal
has positive inner product with $v$,
since $|v|^2>0$ and $v$ is a positive combination of the normals.
The upper bound follows from $Q(z)=0$ and the $\sigma$-Lipschitz
property of $Q$. By \eqref{densSector} and $\Lambda(z+v)\asymp\Lambda(z)$,
\begin{equation}\label{conelower}
 \begin{aligned}
 \int_{C_{jk}(z)}\Lambda(z+v)^2\varphi_r(z+v)\,dv
 &\ge c \Lambda(z)^2\varphi_r(z)\int_0^{\theta_{jk}}\!
                      \int_0^{1/(4\Lambda(z))}u\,du\,d\theta\\
 &= (c/32)\theta_{jk}\varphi_r(z).
 \end{aligned}
\end{equation}
In \eqref{conelower}, the factor $\Lambda^2$ cancels the square of
the sector radius. Integrate \eqref{conelower} over points with
exactly two active constraints and sum over pairs. By \eqref{nearest}
the images are disjoint, and by \eqref{Qsector} they lie in
$\{0<Q\le C\sigma/\Lambda\}$. The exceptional points of each ridge
have measure zero by the argument following \eqref{slice}. Hence,
for almost every $\tau$,
\begin{equation}\label{tubes}
 \sum_{0<\theta_{jk}<\pi,\ j<k}\theta_{jk}
 \int_{F_{jk}}\varphi_r\,dS_{r-2}
 \le C\E_G \Lambda(G)^2\one_{\{0<Q(G)\le C\sigma/\Lambda(G)\}} .
\end{equation}
For each fixed $s$, conditioning on $\mathcal F_t$ fixes $y(s)$ and
leaves $\tau$ independent. By the argument for \eqref{slice}, the set of $\tau$
for which a multiple intersection has positive ridge measure is
conditionally null. Tonelli's theorem therefore gives a null set
under the joint integration over $s$, the observations and $\tau$.

\step{Returning to the random sum}
Fix $G,\tau$ and put $\ell_*=C\sigma/\Lambda(G)$. Write $Q_s$ to indicate the
dependence on $y(s)$, and set
$M_*=\max_j(S_j-b_j+\sigma u_j^\top G-\tau_j)$. By \eqref{tubeassum},
\begin{equation}\label{Qpaths}
 Q_{s'}(G)-Q_s(G)\ge (s'-s)/2\quad(s'\ge s),\qquad
 |Q_s(G)-M_*|\le2w.
\end{equation}
For the first inequality in \eqref{Qpaths}, evaluate the later maximum
at an index attaining the earlier one. The set
$\{s:0<Q_s(G)\le\ell_*\}$ therefore has length at most $2\ell_*$.
The second inequality in \eqref{Qpaths} makes this set empty unless
$-2w\le M_*\le\ell_*+2w$. Consequently,
\begin{equation}\label{pathlength}
 \frac1{2w}\int_{-w}^w \mathcal W\one_{\{0<Q_s(G)\le \ell_*\}}\,ds
 \le \mathcal W\min(1,\ell_*/w)\one_{\{-2w\le M_*\le \ell_*+2w\}} .
\end{equation}
Condition on $(G,\tau)$. By the independent construction in
Lemma~\ref{lem:weighted}, the pair $(S,\mathcal W)$ retains its joint
law. The thresholds $b_j-\sigma u_j^\top G+\tau_j$ in $M_*$ and the
interval $[-2w,\ell_*+2w]$ are now fixed. Thus \eqref{wshell} with
$q=1$ bounds the conditional mean of
$\mathcal W\one_{\{-2w\le M_*\le\ell_*+2w\}}$ by
$Cg\sqrt L\,(\ell_*+4w+\epsilon)$. Applying this bound to
\eqref{pathlength} and using conditional Tonelli on the left gives
\begin{equation}\label{shortbound}
 \begin{aligned}
 B(G,\tau)
 &:=\left\langle \E\!\left[\mathcal W\one_{\{0<Q_s(G)\le\ell_*\}}
                                      \mid G,\tau\right]\right\rangle\\
 &\le Cg\sqrt L\,\min(1,\ell_*/w)(\ell_*+4w+\epsilon)
 \le Cg\sqrt L\,\ell_* .
 \end{aligned}
\end{equation}
Indeed, for $\ell_*\le w$ the product is at most $(\ell_*/w)6w$, and for
$\ell_*>w$ it is at most $6\ell_*$, since $\epsilon\le w$.
Write $R_{\rm ang}$ for the left side of \eqref{sector}.
Substituting \eqref{ridge} cancels $\sin\theta_{jk}$ for
$0<\theta_{jk}<\pi$. By \eqref{tubes} and Tonelli's theorem,
\[
 R_{\rm ang}\le\frac{C}{\sigma^2}\E_{G,\tau}\big[\Lambda(G)^2B(G,\tau)\big]
 \le \frac{Cg\sqrt L}{\sigma}\E_G\Lambda(G)
 \le \frac{CgL}{\sigma}.
\]
The second inequality uses \eqref{shortbound} with
$\ell_*=C\sigma/\Lambda(G)$, and the third uses \eqref{projection}.
This proves \eqref{sector} and hence \eqref{radial}.
All estimates are uniform for $0\le\epsilon\le h\le w$ and
$\delta gL\le1/\sqrt{32\pi}$, so the constant in \eqref{radial}
is independent of $A,B_0$.
\end{proof}

\appendix
\section{Stability of the logarithmic Hessian}\label{sec:stab}
Pr\'ekopa's marginalization theorem \cite{Prekopa} gives log-concavity
of $p_j$ in \eqref{smooth}. The comparison in \eqref{stability}
also requires control of how its logarithmic curvature changes with
$y$. We obtain this control from the variational identity
\eqref{varprinciple}, using integration by parts as in the
Brascamp--Lieb inequality \cite{BL,CCL}.

\begin{proof}[Proof of Lemma~\ref{lem:stab}]
\step{Two norms of the Hessian}
Differentiating \eqref{smooth} gives
$D_v\log w_j=(v_j-2\sum_k\pi_kv_k)/h$.
Thus $|D_v\log w_j|\le3\nm v_\infty/h$ since $\sum_k\pi_k\le1$.
The formula
\[
 D_v\log p_j(t,y)=\E_G\!\left[
  \frac{w_j(y+\sqrt t\,UG)}{p_j(t,y)}D_v\log w_j(y+\sqrt t\,UG)\right]
\]
expresses $D_v\log p_j$ as a weighted average of $D_v\log w_j$.
Integrating the derivative bound along the segment from $y$ to $y'$
gives
\begin{equation}\label{logweights}
 |D_v\log p_j|\le3\nm v_\infty/h,\qquad
 e^{-3\eta}\le \frac{p_j(t,y')}{p_j(t,y)}\le e^{3\eta}.
\end{equation}
The ratio estimate includes $w_j$ by taking $t=0$. Since
$(D^{-1}Hv)_j=D_v\log p_j$, \eqref{logweights} proves the
maximum-norm bound in \eqref{basic}.

For the matrix bound, first set $t=0$. At an arbitrary $x$ write
$D_0=\diag(w_j(x))$, $H_0=D^2 f_0(x)$ and
$b=(\sqrt{\pi_1(x)},\ldots,\sqrt{\pi_m(x)})^\top$. From
$\partial_k w_j=h^{-1}w_j(\one_{\{j=k\}}-2\pi_k)$ we obtain
\begin{equation}\label{rankone}
 D_0^{-1/2}H_0D_0^{-1/2}=h^{-1}(\Id-2bb^\top).
\end{equation}
Since $|b|^2=1-\pi_0(x)\le1$, \eqref{rankone} implies
$-D_0/h\preceq H_0\preceq D_0/h$. Evaluate these inequalities at
$x=y+\sqrt t\,UG$ and average over $G$. By \eqref{smooth},
$\E_G H_0=H$ and $\E_G D_0=D$. Thus $-D/h\preceq H\preceq D/h$.
Conjugating by $D^{-1/2}$ and using \eqref{forms} yields
\begin{equation}\label{weightedI}
 I(v)=\nm{D^{-1/2}HD^{-1/2}D^{1/2}v}_2^2\le h^{-2}\nm v_D^2 .
\end{equation}

\step{A variational identity}
Fix $j$ and put $U_t=\sqrt{t}\,U$, $\mathsf V=-\log w_j$ and
\begin{equation}\label{tilted}
 \mathsf A(x)=D^2 \mathsf V(x)=\frac{2}{h^2}\big(\diag(\pi)-\pi\pi^\top\big)(x),
 \qquad
 d\nu(z)=\frac{w_j(y+U_t z)}{p_j(y)}\varphi_r(z)\,dz .
\end{equation}
Here $\pi=(\pi_1,\ldots,\pi_m)^\top$ omits the baseline $\pi_0$.
The formula for $\mathsf A$ in \eqref{tilted} follows by differentiating
$\mathsf V(x)=\log h-x_j/h+2\log(1+\sum_k e^{x_k/h})$.
In expressions under $\nu$ evaluate $\mathsf V,\mathsf A$ at $y+U_t z$.
Differentiating $w_j=e^{-\mathsf V}$ under the integral gives
\[
 \frac{D_vp_j}{p_j}=-\E_\nu D_v \mathsf V,\qquad
 \frac{D_v^2p_j}{p_j}=\E_\nu\big[(D_v \mathsf V)^2-\mathsf A[v,v]\big].
\]
Thus
\begin{equation}\label{kloss}
 K_j(v)=\left(\frac{D_v p_j}{p_j}\right)^2-\frac{D_v^2p_j}{p_j}
       =\E_\nu \mathsf A[v,v]-\Var_\nu(D_v \mathsf V).
\end{equation}
When the two terms in \eqref{kloss} nearly cancel, comparing them
separately loses precision. Instead we express $K_j(v)$ as an
infimum of nonnegative integrals. With $\nm{\cdot}_{\rm F}$ denoting
the Frobenius norm, the identity is
\begin{equation}\label{varprinciple}
 K_j(v)=\inf_{\psi\in C_c^\infty(\R^r)}
 \E_\nu\!\left[
 \mathsf A[v-U_t\nabla\psi,v-U_t\nabla\psi]
 +\nm{\nabla\psi}_2^2+\nm{D^2\psi}_{\rm F}^2\right].
\end{equation}

The proof of \eqref{varprinciple} has two steps. We first represent
the variance in \eqref{kloss} by a supremum over test functions.
Integration by parts then completes the square in $\mathsf A$.

\step{Density of the range}
Set $\mathsf Q(z)=|z|^2/2+\mathsf V(y+U_t z)$. Then $d\nu$ is proportional to
$e^{-\mathsf Q(z)}\,dz$. On $C_c^\infty(\R^r)$ define
\[
 \mathcal L=-\Delta+\nabla \mathsf Q\cdot\nabla
            =-e^{\mathsf Q}\operatorname{div}(e^{-\mathsf Q}\nabla).
\]
For smooth $b$ and compactly supported smooth $\psi$,
\begin{equation}\label{byPartsNu}
 \E_\nu b\,\mathcal L\psi=\E_\nu\nabla b\cdot\nabla\psi.
\end{equation}
We show that the closure of the range of $\mathcal L$ in $L^2(\nu)$
is the full mean-zero subspace.
Constants are orthogonal to the range by \eqref{byPartsNu} with $b=1$.
Conversely, a function $u$ orthogonal to the range satisfies
$\operatorname{div}(e^{-\mathsf Q}\nabla u)=0$ in distributions.

We first show that $u$ has locally square-integrable weak derivatives.
On each compact set the smooth density
is bounded above and away from zero. Thus $u\in L^2_{\rm loc}(dz)$,
and the distributional equation expands to
$\Delta u=\nabla \mathsf Q\cdot\nabla u$. For a smooth compactly supported
cutoff $\chi$ let $b=\chi\nabla \mathsf Q+2\nabla\chi$. The product rule gives
\begin{equation}\label{localPDE}
 \Delta(\chi u)=\operatorname{div}(bu)+(\Delta\chi-\operatorname{div}b)u
              =\operatorname{div}F+f ,
\end{equation}
where $F=bu$ and $f=(\Delta\chi-\operatorname{div}b)u$ belong to $L^2(dz)$.
With the Fourier convention $\widehat{\partial_j f}=\mathrm i\xi_j\hat f$,
taking Fourier transforms in \eqref{localPDE} gives, for $|\xi|\ge1$,
\[
 |\xi|\,|\widehat{\chi u}(\xi)|
   \le |\widehat F(\xi)|+|\widehat f(\xi)|.
\]
On $|\xi|<1$ the left side is at most $|\widehat{\chi u}(\xi)|$.
Plancherel gives $\chi u\in H^1$, hence $u\in H^1_{\rm loc}$.
The weak equation $\int\nabla u\cdot\nabla\phi\,d\nu=0$ now extends
by smooth approximation on compact sets to $\phi=\chi^2 u$.
Consequently
\begin{equation}\label{localEnergy}
 \begin{aligned}
 \int\chi^2|\nabla u|^2\,d\nu
 &=-2\int\chi u\,\nabla u\cdot\nabla\chi\,d\nu\\
 &\le 2\left(\int\chi^2|\nabla u|^2\,d\nu\right)^{1/2}
        \left(\int u^2|\nabla\chi|^2\,d\nu\right)^{1/2}.
 \end{aligned}
\end{equation}
Choose $\chi=1$ on the ball of radius $b_0$, vanishing outside the
ball of radius $2b_0$, with $|\nabla\chi|\le C/b_0$. Squaring the
bound in \eqref{localEnergy} and cancelling the common factor when
it is nonzero gives
$\int_{|z|\le b_0}|\nabla u|^2\,d\nu\le C b_0^{-2}\E_\nu u^2$.
Letting $b_0\to\infty$ gives $\nabla u=0$ almost everywhere.
Thus the orthogonal complement of the range consists of the constants,
which proves
\begin{equation}\label{rangeNu}
 \overline{\mathcal L(C_c^\infty(\R^r))}^{\,L^2(\nu)}
   =\{b\in L^2(\nu):\E_\nu b=0\}.
\end{equation}

\step{Completing the square}
Set $\kappa=D_v\mathsf V(y+U_t z)$ and
$\kappa^\circ=\kappa-\E_\nu\kappa$. By \eqref{logweights} at $t=0$,
$|\kappa|\le3\nm v_\infty/h$. Since \eqref{byPartsNu} with $b=1$
gives $\E_\nu\mathcal L\psi=0$,
\[
 2\E_\nu\kappa\mathcal L\psi-\E_\nu(\mathcal L\psi)^2
 =\Var_\nu(\kappa)-\E_\nu(\kappa^\circ-\mathcal L\psi)^2 .
\]
By \eqref{rangeNu} the squared distance on the right has infimum
zero. Hence
\begin{equation}\label{varDual}
 \Var_\nu(\kappa)=\sup_{\psi\in C_c^\infty(\R^r)}
 \big\{2\E_\nu\kappa\mathcal L\psi-\E_\nu(\mathcal L\psi)^2\big\}.
\end{equation}
As $\nabla_z\kappa=U_t^\top\mathsf A v$, \eqref{byPartsNu} gives
\begin{equation}\label{mixedenergy}
 \E_\nu\kappa\mathcal L\psi=\E_\nu\mathsf A[v,U_t\nabla\psi].
\end{equation}
Differentiating $\mathcal L\psi$ yields
$\partial_l\mathcal L\psi=\mathcal L(\partial_l\psi)
+\sum_k(\partial_{lk}\mathsf Q)\partial_k\psi$. Applying
\eqref{byPartsNu} twice gives
\begin{equation}\label{bochner}
 \begin{aligned}
 \E_\nu(\mathcal L\psi)^2
 &=\sum_l\E_\nu(\partial_l\psi)\,\partial_l\mathcal L\psi\\
 &=\sum_l\E_\nu(\partial_l\psi)\mathcal L(\partial_l\psi)
   +\E_\nu D^2\mathsf Q[\nabla\psi,\nabla\psi]\\
 &=\E_\nu\{\nm{D^2\psi}_{\rm F}^2+\nm{\nabla\psi}_2^2+
               \mathsf A[U_t\nabla\psi,U_t\nabla\psi]\},
 \end{aligned}
\end{equation}
where $D^2\mathsf Q=I_r+U_t^\top\mathsf A U_t$.
Insert \eqref{mixedenergy} and \eqref{bochner} into \eqref{varDual},
then subtract the supremum from $\E_\nu\mathsf A[v,v]$ in
\eqref{kloss}. For each $\psi$ the three terms involving $\mathsf A$ reduce to
\[
 \mathsf A[v,v]-2\mathsf A[v,U_t\nabla\psi]+\mathsf A[U_t\nabla\psi,U_t\nabla\psi]
 =\mathsf A[v-U_t\nabla\psi,v-U_t\nabla\psi],
\]
which proves \eqref{varprinciple}.

\step{Comparing nonnegative integrals}
The matrix $\mathsf A$ is positive semidefinite. In fact, with $v_0=0$,
\begin{equation}\label{pairenergy}
 \mathsf A[v,v]=\frac{2}{h^2}\sum_{0\le k<l\le m}\pi_k\pi_l(v_k-v_l)^2 .
\end{equation}
At fixed $z$, denote $\mathsf A(y+U_t z)$ by $\mathsf A_y$
and the corresponding probability measure by $\nu_y$.
For $\eta=\nm{y'-y}_\infty/h$, each numerator and the common
denominator in \eqref{smooth} change by factors in
$[e^{-\eta},e^\eta]$. Thus each product $\pi_k\pi_l$ in
\eqref{pairenergy} changes by a factor in $[e^{-4\eta},e^{4\eta}]$.
Applying \eqref{logweights} to both $w_j$ and $p_j$ in \eqref{tilted}
yields the second comparison in
\begin{equation}\label{compareenergy}
 e^{-4\eta}\mathsf A_y\preceq \mathsf A_{y'}\preceq e^{4\eta}\mathsf A_y,
 \qquad e^{-6\eta}\le\frac{d\nu_{y'}}{d\nu_y}\le e^{6\eta}.
\end{equation}
For a fixed $\psi$, let $\mathcal Q_y(\psi)$ denote its integral
in \eqref{varprinciple}. The vector $v-U_t\nabla\psi(z)$ is the
same at both base points. Each integrand is nonnegative, so
\eqref{compareenergy} gives
\[
 e^{-10\eta}\mathcal Q_y(\psi)\le\mathcal Q_{y'}(\psi)
 \le e^{10\eta}\mathcal Q_y(\psi).
\]
Taking infima over the common class $C_c^\infty(\R^r)$ in
\eqref{varprinciple} proves
\begin{equation}\label{Kcomp}
 0\le e^{-10\eta}K_{j,y}(v)\le K_{j,y'}(v)
 \le e^{10\eta}K_{j,y}(v).
\end{equation}

Choosing $\psi=0$ in \eqref{varprinciple} and using
$\mathsf A[v,v]\le 2h^{-2}\sum_k\pi_kv_k^2$ gives
\begin{equation}\label{Kweights}
 K_j(v)\le 2h^{-2}\nm v_\infty^2,\qquad
 K(v)\le\frac{2}{h^2}\E_G\!\left[\sum_j w_j\sum_k\pi_kv_k^2\right]
       \le\frac{2}{h^2}\nm v_D^2 .
\end{equation}
For $K(v)$, multiply $K_j(v)\le\E_\nu\mathsf A[v,v]$ by $p_j$
and sum, using \eqref{tilted}. Then apply $\sum_j w_j\le\pi_0/h$
and $w_k=\pi_0\pi_k/h$ in \eqref{smooth}.
Adding \eqref{weightedI} and \eqref{Kweights} proves the bound on
$J$ in \eqref{basic}.

\step{The full quadratic form}
Write $z=y'-y$ and $y_u=y+uz$, $0\le u\le1$.
For $\Delta_j=D_v\log p_j(y')-D_v\log p_j(y)$,
Cauchy--Schwarz for the positive semidefinite form $K_{j,y_u}$
and \eqref{Kcomp}--\eqref{Kweights} give
\begin{equation}\label{scorechange}
 |\Delta_j|\le\int_0^1
 \sqrt{K_{j,y_u}(v)K_{j,y_u}(z)}\,du
 \le C\eta\sqrt{K_{j,y}(v)} .
\end{equation}
Indeed $K_{j,y_u}(z)\le2\eta^2$ and
$K_{j,y_u}(v)\le e^{10u\eta}K_{j,y}(v)$. For
$\xi_j=D_v\log p_j(y)$, \eqref{scorechange} and
$2|\xi_j|\sqrt{K_{j,y}(v)}\le\xi_j^2+K_{j,y}(v)$ imply
\[
 |(\xi_j+\Delta_j)^2-\xi_j^2|\le 2|\xi_j\Delta_j|+\Delta_j^2
 \le C\eta\big(\xi_j^2+K_{j,y}(v)\big).
\]
For $p_j'=p_j(y')$, write the difference of the weighted squares as
$p_j'((\xi_j+\Delta_j)^2-\xi_j^2)+(p_j'-p_j)\xi_j^2$.
By \eqref{logweights}, $p_j'\le Cp_j$ and $|p_j'-p_j|\le C\eta p_j$.
By \eqref{Kcomp},
$|K_{j,y'}(v)-K_{j,y}(v)|\le(e^{10\eta}-1)K_{j,y}(v)
\le C\eta K_{j,y}(v)$. Summing the weighted differences in
\eqref{forms} gives
\begin{equation}\label{IKchange}
 |I_{y'}(v)-I_y(v)|+|K_{y'}(v)-K_y(v)|\le C\eta J_y(v).
\end{equation}
Since $J=I+K$, \eqref{IKchange} implies the estimate for $J$ in
\eqref{stability}. Subtracting instead and using \eqref{difference}
gives \eqref{Pdiff}. Finally, by \eqref{facechain},
\[
 D^3 f[z,v,v]=\sum_j z_j p_j\{(D_v\log p_j)^2-K_j(v)\},
\]
so \eqref{Kcomp} and \eqref{forms} give \eqref{cubebase}.
\end{proof}

\section{An interval for very small summands}\label{sec:middle}

Suppose $\mu<\lambda$, so $h<N^{-2}$ by \eqref{split}. On this interval we use the
unmodified $f_t$. We follow the small-time argument of
\cite[Supplement, Appendix~G]{CCKK}. Lemma~\ref{lem:fourier}
adapts \cite[Supplement, Lemma~G.1, p.~S2]{CCKK} to a sum with one
row deleted. Two features control the powers of $m$. A cubic term
carries a factor $t$ by \eqref{calib}, and the ends of this interval
satisfy $\sqrt\mu=hN$ and $\sqrt\lambda=1/N$ by \eqref{split}.

\subsection{Local probabilities in one and two dimensions}
\begin{lemma}[One and two coordinates after deletion]\label{lem:fourier}
Let $t\le1/2$, fix $i$, and write $z=Y_i+c$ for any deterministic $c\in\R^m$.
Put $q_{jk}=2\pi_0\pi_j\pi_k/h^2$ for $j\ne k$, and $\nu_{jk}=\sqrt{1-\rho_{jk}^2}$. Then
\begin{equation}\label{fourier}
 \E w_j(z)\le C,\qquad
 \E q_{jk}(z)\le C/\nu_{jk}\quad\text{if }\nu_{jk}>0 .
\end{equation}
\end{lemma}
\begin{proof}
Consider the indicated one or two coordinates in dimension $k_0=1$ or $2$ and denote
their principal covariance matrix in $\Sigma$ by $S_0$. Let $\phi$ be the
characteristic function of this projection of $Y_i$. In the cube $\nm u_\infty\le
c_0/h$ with $c_0=1/8$,
\begin{equation}\label{charproj}
 |\phi(u)|\le C\exp(-c u^\top S_0 u).
\end{equation}
Indeed, by \eqref{path}, each projected summand $V$ of $Y$ and
an independent copy $V'$ satisfy
$|u^\top(V-V')|\le4\delta\nm u_1\le8c_0\delta/h\le1$
by \eqref{scales}. Hence
\begin{equation}\label{charrow}
 1-|\E e^{\mathrm i u^\top V}|^2
 =\E[1-\cos(u^\top(V-V'))]\ge c\,u^\top\Cov(V)u .
\end{equation}
Here we used $1-\cos s\ge s^2/4$ on $[-1,1]$ and
$\E(u^\top(V-V'))^2=2u^\top\Cov(V)u$.
Let $S_i$ denote the covariance of the projection of $X_i$.
Use $1-x\le e^{-x}$ in \eqref{charrow}, take square roots and
multiply over all rows except $i$. By \eqref{calib} this gives
\[
 |\phi(u)|\le \exp\{-c(1-t)u^\top(S_0-S_i)u\}.
\]
The variance $u^\top S_i u$ before the Bernoulli rescaling is at most
$\delta^2\nm u_1^2\le4c_0^2\delta^2/h^2\le4c_0^2$.
Since $1-t\ge1/2$, this proves \eqref{charproj}
even when deleting the row changes the rank.

For the projected random vector $T$ and any cube center $z_0$, we claim
\begin{equation}\label{cubeprob}
 \Prb\{\nm{T-z_0}_\infty\le h/2\}
 \le Ch^{k_0}\int_{\nm u_\infty\le c_0/h}|\phi(u)|\,du .
\end{equation}
To prove \eqref{cubeprob}, fix $a=c_0/4$ and let
$K(x)=(\sin(ax/h)/(ax/h))^2$, with $K(0)=1$.
We have $K\ge c>0$ on $[-h/2,h/2]$ and $K\ge0$ on $\R$. Using
$\sin s/s=\frac12\int_{-1}^1 e^{\mathrm i us}\,du$ twice shows
\begin{equation}\label{fourierK}
 K(x)=\int_{-2a/h}^{2a/h}e^{\mathrm i v x}
        \frac{h}{2a}\left(1-\frac{h|v|}{2a}\right)\,dv.
\end{equation}
The cube indicator in \eqref{cubeprob} is bounded by
$C\prod_l K(T_l-(z_0)_l)$. Substitute \eqref{fourierK} and use
Fubini. Each triangular weight is at most $Ch$, and the translated
characteristic function has modulus $|\phi|$, proving \eqref{cubeprob}.
If $S_0$ is positive definite, \eqref{charproj} gives
\begin{equation}\label{freqdet}
 \int_{\nm u_\infty\le c_0/h}|\phi(u)|\,du
 \le C\int_{\R^{k_0}} e^{-c u^\top S_0 u}\,du
 \le C(\det S_0)^{-1/2}
\end{equation}
by the change of variables $v=S_0^{1/2}u$. In one dimension the
determinant is $1$, and for a pair it is $\nu_{jk}^2$.
Since
\[
 w_j(z)\le h^{-1}e^{-|z_j|/h},\qquad
 q_{jk}(z)\le 2h^{-2}\exp\big(-(|z_j|+|z_k|)/(2h)\big),
\]
we can sum \eqref{cubeprob} with exponential weights, using
\eqref{freqdet} for the integral. On
$[lh,(l+1)h)$, $e^{-|x|/(2h)}\le e^{1/2}e^{-|l|/2}$. Thus in
dimension $k_0$ the factor $h^{-k_0}$ cancels the cube volume and
the remaining sum is bounded by
$C(\sum_{l\in\mathbb Z}e^{-|l|/2})^{k_0}/\sqrt{\det S_0}$.
The bound on $w_j$ follows from \eqref{densityenv}. For the pair use
$\pi_0\pi_j\pi_k\le\sqrt{(\pi_0\pi_j)(\pi_0\pi_k)}$.
This proves \eqref{fourier} uniformly in the translation.
\end{proof}

\subsection{The two bounds for a pair}
Take a copy $(X_i')_{i\le n}$ of the entire array, independent of
all the original variables. Let $A_i,C_i$ each be either $X_i$ or $X_i'$ with any
fixed choices, allowing equality. Thus the two directions can be dependent. Write
$A_i=U\alpha_i$, $C_i=U\chi_i$. The two equalities in
\eqref{momentpairs} follow from \eqref{factor}, since either choice
at row $i$ has the law of $X_i$. We have
\begin{equation}\label{momentpairs}
 \sum_i\E|\alpha_i|^2=\sum_i\E|\chi_i|^2=r,\qquad
 \sum_i\E |B_{jk}(C_i)|\le C\nu_{jk}^2 ,
\end{equation}
where $B_{jk}(v)=2v_jv_k-\rho_{jk}(v_j^2+v_k^2)$.
For the inequality in \eqref{momentpairs}, take $\xi\in\{-1,1\}$
with $\xi\rho_{jk}=|\rho_{jk}|$ and write
\[
 B_{jk}(v)=-\xi(v_j-\xi v_k)^2+(\xi-\rho_{jk})(v_j^2+v_k^2).
\]
Indeed, $\sum_i\E((C_i)_j-\xi(C_i)_k)^2=2(1-|\rho_{jk}|)$.
Thus the sum of expected absolute values is at most
$4(1-|\rho_{jk}|)\le4\nu_{jk}^2$. In particular $B_{jk}(C_i)=0$
almost surely for $\nu_{jk}=0$.

\begin{lemma}[Taylor remainders]\label{lem:remainder}
For $\mu\le t\le\lambda$ let $\sigma=\sqrt t$. Let $R_i$ be auxiliary
random variables jointly independent of the two arrays, the Bernoulli
variables and the Gaussian $G$ in \eqref{smooth}. For each $i$, set
$\mathcal A_i=\sigma(X_i,X_i',\eta_i,R_i)$ and let $c_i$ be any
$\mathcal A_i$-measurable vector in $\R^m$. Then
\begin{align}
 \sum_i\E |D^3 f_t(Y_i+c_i)[X_i,X_i,X_i]|
 &\le C mr\delta/t ,\label{thirdmid}\\
 \sum_i\E |D^4 f_t(Y_i+c_i)[A_i,A_i,C_i,C_i]|
 &\le C\left(\frac{mr\delta^2}{t^{3/2}}
 +\frac{m^2\sqrt r\,\delta^2}{h\sqrt t}\right).\label{fourthmid}
\end{align}
\end{lemma}
\begin{proof}
\step{Moving derivatives to the Gaussian density}
For a smooth bounded function $b$ with bounded derivatives and
$k=1,2,3$, define
\[
 \mathcal T_\sigma b(z)=\E_G b(z+\sigma UG),\qquad
 \mathcal H_k(G;v_1,\ldots,v_k)
  =\frac{(-1)^kD_{v_1}\cdots D_{v_k}\varphi_r(G)}{\varphi_r(G)} .
\]
Since differentiation of $b(z+\sigma UG)$ in $G$ along $v$
is $\sigma$ times differentiation in $z$ along $Uv$, integrations
by parts give
\begin{equation}\label{moveGaussian}
 D_{Uv_1}\cdots D_{Uv_k}\mathcal T_\sigma b(z)
 =\sigma^{-k}\E_G\big[b(z+\sigma UG)\mathcal H_k(G;v_1,\ldots,v_k)\big].
\end{equation}
For $g_j=v_j^\top G$ and $a_{jl}=v_j^\top v_l$ the three polynomials are
\[
 g_1,\quad g_1g_2-a_{12},\quad
 g_1g_2g_3-a_{12}g_3-a_{13}g_2-a_{23}g_1 .
\]
Let $m_k=\E|N(0,1)|^k$.
Then $\E|g_j|^k=m_k|v_j|^k$. For the cubic product H\"older's
inequality gives
\[
 \E |g_1g_2g_3|\le
 \prod_{j=1}^3(\E|g_j|^3)^{1/3}=m_3\prod_{j=1}^3 |v_j|.
\]
Each contraction costs at most
$|a_{12}|\E|g_3|\le m_1 |v_1||v_2||v_3|$, after relabeling.
For the quadratic polynomial, Cauchy--Schwarz gives
$\E|g_1g_2-a_{12}|\le2|v_1||v_2|$. Together with the linear case
this proves the dimension-free estimate
\begin{equation}\label{hermite}
 \E_G|\mathcal H_k(G;v_1,\ldots,v_k)|\le C_k\prod_{l=1}^k|v_l|,
 \qquad 1\le k\le3 .
\end{equation}

By \eqref{path}, $Y_i$ depends only on $(X_l,\eta_l)$ for $l\ne i$.
Hence $Y_i$ is independent of $\mathcal A_i\vee\sigma(G)$.
Conditioning on this sigma-field fixes $c_i+\sigma UG$ and both
directions $A_i,C_i$. Apply \eqref{fourier} at this fixed translation,
multiply by any nonnegative $\mathcal A_i\vee\sigma(G)$-measurable
weight $T$, and take expectations. This gives
\begin{equation}\label{weightedfourier}
 \begin{aligned}
 \E[T w_j(Y_i+c_i+\sigma UG)]&\le C\E T,\\
 \E[T q_{jk}(Y_i+c_i+\sigma UG)]&\le (C/\nu_{jk})\E T
             \qquad(\nu_{jk}>0).
 \end{aligned}
\end{equation}
For the cubic term, $D_{X_i}f_0=\sum_j (X_i)_j w_j$ by
\eqref{smooth}. In \eqref{moveGaussian} hold the argument $Y_i+c_i$
and the direction $X_i=U\zeta_i$ fixed while integrating over $G$.
After taking absolute values, use \eqref{weightedfourier} with
$T=|(X_i)_j|\,|\mathcal H_2(G;\zeta_i,\zeta_i)|$. Since $G$ is
independent of $\mathcal A_i$, \eqref{hermite} applies conditionally
on $\mathcal A_i$. Thus
\begin{align*}
 &\E|D^3f_t(Y_i+c_i)[X_i,X_i,X_i]|\\
 &\quad\le \sigma^{-2}\sum_j\E\!\left[
 |(X_i)_j|\,|\mathcal H_2(G;\zeta_i,\zeta_i)|\, w_j(Y_i+c_i+\sigma UG)\right]\\
 &\quad\le Cm\delta\sigma^{-2}\E|\zeta_i|^2 .
\end{align*}
Sum over $i$ and use \eqref{factor} to obtain \eqref{thirdmid}.

\step{Separating single coordinates from pairs}
For the fourth derivative start with the identity
\begin{equation}\label{splitH}
 D^2 f_0[v,v]=\sum_j v_j^2 D_{\Sigma e_j} w_j
  -\sum_{j<k} B_{jk}(v) q_{jk}.
\end{equation}
To verify \eqref{splitH}, use $\partial_k w_j=-q_{jk}$ for $k\ne j$ and
$\Sigma_{jj}=1$ to obtain
\[
 \partial_j w_j=D_{\Sigma e_j}w_j+\sum_{k\ne j}\rho_{jk}q_{jk}.
\]
The two diagonal contributions for an unordered pair are
$\rho_{jk}(v_j^2+v_k^2)q_{jk}$ and the mixed contribution is
$-2v_jv_k q_{jk}$. Their sum is $-B_{jk}(v)q_{jk}$.

Use $v=C_i$ and differentiate the convolution of \eqref{splitH}
twice along $A_i$. For each single-coordinate term move all three
derivatives to the Gaussian, using $\Sigma e_j=Uu_j$. By
\eqref{moveGaussian}, \eqref{weightedfourier} and \eqref{hermite},
the sum of absolute contributions for index $j$ satisfies
\begin{align*}
 &\sum_i\E\left|(C_i)_j^2D_{A_i}^2D_{\Sigma e_j}
                  \mathcal T_\sigma w_j(Y_i+c_i)\right|\\
 &\quad\le C\sigma^{-3}\sum_i\E\big[(C_i)_j^2
          |\mathcal H_3(G;\alpha_i,\alpha_i,u_j)|\big]
 \le C\sigma^{-3}\delta^2\sum_i\E|\alpha_i|^2 .
\end{align*}
Here $|u_j|=1$. Sum over $j$ and use \eqref{momentpairs} to get
$Cmr\delta^2/\sigma^3$.

\step{Removing the small determinant}
Fix a pair with $\nu=\nu_{jk}>0$. The quantity to estimate is
\[
 \mathcal E_{jk}=\sum_i\E\left[|B_{jk}(C_i)|\,
      \big|D_{A_i}^2\mathcal T_\sigma q_{jk}(Y_i+c_i)\big|\right].
\]
Moving both derivatives to the Gaussian by \eqref{moveGaussian}
and applying \eqref{weightedfourier} and \eqref{hermite} gives
\begin{equation}\label{pairgaussian}
 \mathcal E_{jk}\le \frac C{\nu\sigma^2}\sum_i\E\big[
   |B_{jk}(C_i)|\,|\mathcal H_2(G;\alpha_i,\alpha_i)|\big]
 \le \frac{Cr\delta^2}{\nu\sigma^2} ,
\end{equation}
since $|B_{jk}(C_i)|\le4\delta^2$ and $\sum_i\E|\alpha_i|^2=r$
by \eqref{momentpairs}. For a second estimate keep both
derivatives on $q_{jk}$. If $\nm v_\infty\le\delta$, then
\begin{align*}
 D_v\log q_{jk}&=h^{-1}(v_j+v_k-3\textstyle\sum_l\pi_lv_l),\\
 D_v^2\log q_{jk}
 &=-3h^{-2}\left(\textstyle\sum_l\pi_lv_l^2-(\sum_l\pi_lv_l)^2\right).
\end{align*}
The first quantity has absolute value at most $5\delta/h$, and the
second at most $3\delta^2/h^2$. Thus
$|D_v^2q_{jk}|\le28(\delta/h)^2 q_{jk}$. By
\eqref{weightedfourier} and \eqref{momentpairs},
\begin{equation}\label{pairlogistic}
 \mathcal E_{jk}\le \frac{C\delta^2}{h^2\nu}\sum_i\E|B_{jk}(C_i)|
 \le C\delta^2\nu/h^2 .
\end{equation}
The geometric mean of \eqref{pairgaussian} and \eqref{pairlogistic}
gives $\mathcal E_{jk}\le C\sqrt r\,\delta^2/(h\sigma)$, uniformly in
$\nu>0$. Pairs with $\nu=0$ vanish by \eqref{momentpairs}. Summing
over at most $m^2/2$ pairs and adding the single-coordinate
contribution $Cmr\delta^2/\sigma^3$ proves \eqref{fourthmid}.
\end{proof}

\subsection{Integration}
\begin{proof}[Proof of Proposition~\ref{prop:middle}]
In \eqref{exact} take $a=0$ and set
$G_i(u)=f_t(x_i+uX_i)$ with $x_i=Y_i-b+s\one$. We need one further
order of expansion beyond \eqref{delerror}. Taylor's formula gives
\begin{equation}\label{taylorpair}
 \begin{aligned}
 G_i(d)-G_i(0)
 &=dG_i'(0)+\frac{d^2}{2}G_i''(0)+\frac{d^3}{6}G_i'''(0)
   +\int_0^d\frac{(d-u)^3}{6}G_i^{(4)}(u)\,du,\\
 G_i'(d)
 &=G_i'(0)+dG_i''(0)+\frac{d^2}{2}G_i'''(0)
   +\int_0^d\frac{(d-u)^2}{2}G_i^{(4)}(u)\,du .
 \end{aligned}
\end{equation}
Multiply the two identities in \eqref{taylorpair} by $\beta'$
and $\beta$, respectively. Since $X_i$ is centered and independent of
$x_i$, $\E G_i'(0)=0$. By \eqref{calib} the next coefficients are
\begin{equation}\label{calcoeff}
 \frac{\beta'd^2}{2}+\beta d=\frac{(\beta d^2)'}2=-\frac12,\qquad
 \frac{\beta'd^3}{6}+\frac{\beta d^2}{2}
     =\frac{(\beta d^3)'}6=-\frac t3 .
\end{equation}
Since $X_i'$ is independent of $x=Y-b+s\one$,
$\E\dS f_t(x)=\sum_i\E D^2f_t(x)[X_i',X_i']$.
Independence from $x_i$ also permits replacing $X_i$ by $X_i'$ in
$\E G_i''(0)$, as in \eqref{condtrace}. Substituting \eqref{taylorpair}
and \eqref{calcoeff} into \eqref{exact} gives
\begin{align}
 \partial_t m_0(t,s)
 ={}&\tfrac12\sum_i\E\left(D^2 f_t(x)[X_i',X_i']
                     -D^2 f_t(x_i)[X_i',X_i']\right)\nonumber\\
 &-\tfrac t3\sum_i\E D^3 f_t(x_i)[X_i,X_i,X_i]+\mathcal E(t,s).
 \label{midexp}
\end{align}
Write $\mathcal B(t)$ for the right side of \eqref{fourthmid}.
The two integrals in \eqref{taylorpair} give
\begin{equation}\label{remint}
 \mathcal E(t,s)=\int_0^d
 \left(\beta'\frac{(d-u)^3}{6}+\beta\frac{(d-u)^2}{2}\right)
       \sum_i\E G_i^{(4)}(u)\,du .
\end{equation}
At each $u$ in \eqref{remint}, \eqref{fourthmid} applies with $A_i=C_i=X_i$ and
$c_i=-b+s\one+uX_i$. Since $d\le2$, $|\beta'|\le3$ and $\beta\le1$,
\eqref{remint} gives $|\mathcal E(t,s)|\le C\mathcal B(t)$.

For the Hessian difference in \eqref{midexp} the directions are
different. With $z_i=d\eta_iX_i$ put
$H_i(u)=D^2f_t(x_i+u z_i)[X_i',X_i']$. Then
\begin{equation}\label{copyrem}
 H_i(1)-H_i(0)=D^3f_t(x_i)[z_i,X_i',X_i']
  +d^2 \eta_i\int_0^1(1-u)D^4f_t(x_i+u z_i)[X_i,X_i,X_i',X_i']\,du .
\end{equation}
Since $X_i$ is independent of $(x_i,X_i',\eta_i)$,
$\E[z_i\mid x_i,X_i',\eta_i]=d\eta_i\E X_i=0$. By multilinearity,
the first term in \eqref{copyrem} has zero conditional mean.
For the integral take absolute values, use $\eta_i\le1$ and apply
\eqref{fourthmid} with $A_i=X_i$, $C_i=X_i'$ and
$c_i=-b+s\one+u z_i$. This bounds the first line of \eqref{midexp}
by $C\mathcal B(t)$ as well. In both estimates we sum over $i$
at a fixed integration point before carrying out the integral.

The factor $t/3$ in \eqref{midexp} cancels $t^{-1}$ in
\eqref{thirdmid}. Combining this estimate with \eqref{remint},
\eqref{copyrem} and \eqref{fourthmid} gives
\[
 |\partial_t m_0(t,s)|\le Cmr\delta+C\mathcal B(t).
\]
Integrating and using
$\int_\mu^\lambda t^{-3/2}dt\le2/\sqrt\mu$ and
$\int_\mu^\lambda t^{-1/2}dt\le2\sqrt\lambda$ gives
\begin{equation}\label{midintegral}
 \begin{aligned}
 \int_\mu^\lambda |\partial_t m_0(t,s)|\,dt
 &\le C\left(mr\delta\lambda+
     \frac{mr\delta^2}{\sqrt\mu}+
     \frac{m^2\sqrt r\,\delta^2\sqrt\lambda}{h}\right)\le C\delta .
 \end{aligned}
\end{equation}
For the last inequality in \eqref{midintegral}, divide by $\delta$.
Use $r\le m$, $\sqrt\mu=hN$, $\sqrt\lambda=1/N$ and $h\ge\delta$
from \eqref{split} and \eqref{scales}. With $N=m^4$ from \eqref{regdef},
the three terms are bounded, respectively, by
\[
 m^2/N^2=m^{-6},\qquad m^2/N=m^{-2},\qquad
 m^{5/2}/N=m^{-3/2}.
\]
At $s=0$, \eqref{midintegral} and \eqref{end} give
$|F(\lambda)-F(\mu)|\le C\delta+2Cgw\le C\delta gL$ by \eqref{scales}.
\end{proof}

\section{Two consequences of the rectangle bound}\label{sec:corollaries}
\subsection{Tail second moments}\label{sec:tailproof}

\begin{proof}[Proof of Corollary~\ref{cor:tail}]
Return to the original $p$ coordinates, with $L=\log(ep)$ and
$g=g_\Sigma$. We use conditional truncation as in
\cite[Appendix~E.1]{CCKK}. Fix $u>0$, put $v=v(u)$, and assume
$g(uL+v/u)$ is smaller than a sufficiently small absolute constant.
Otherwise the bound for this $u$ is trivial. In particular
$\sqrt{Lv}\le(uL+v/u)/2$ is small.

\step{Reveal the large observations}
Let $I_i=\one_{\{\nm{X_i}_\infty>u\}}$ and let $\mathcal F$ reveal
all $I_i$ and $I_i X_i$. Set $\mu_i=\E[X_i\mid\mathcal F]$ and $\mu_\circ=\sum_i\mu_i$.
Let $\mathcal F_i=\sigma(I_i,I_iX_i)$ in this appendix.
Independence across rows implies, for bounded measurable functions
$f_i$,
\begin{equation}\label{rowlaw}
 \E\left[\prod_i f_i(X_i)\,\middle|\,\mathcal F\right]
 =\prod_i\E[f_i(X_i)\mid\mathcal F_i].
\end{equation}
Indeed the two sides have equal integrals over each intersection
$\bigcap_i E_i$ with $E_i\in\mathcal F_i$, by factoring the integrals.
These events form a generating $\pi$-system for $\mathcal F$, so
the monotone class theorem proves \eqref{rowlaw}. It follows that
the rows are conditionally independent and, by truncation,
$\mu_i=\E[X_i\mid\mathcal F_i]$. If $I_i=1$ the row is
known, and otherwise its conditional law is supported on the cube
of radius $u$. Thus given $\mathcal F$ the $X_i-\mu_i$ are independent,
centered and bounded in maximum norm by $2u$. Denote by $C_i$ the covariance of
$X_i$ conditional on $I_i=0$, taking $C_i=0$ if this event is null.
By \eqref{rowlaw} the conditional covariance and its deterministic upper bound are
\begin{equation}\label{condQ}
 Q=\Cov(W-\mu_\circ\mid\mathcal F)=\sum_i(1-I_i)C_i
 \preceq Q_0=\sum_i C_i.
\end{equation}
On $\{I_i=1\}$, $\mu_i=X_i$. On $\{I_i=0\}$, $\mu_i$ is a fixed vector
of norm at most $u$ in maximum norm. Since $\E \mu_i=0$,
\begin{equation}\label{balance}
 \E[(1-I_i)\nm{\mu_i}_\infty]=\nm{\E[I_i X_i]}_\infty
 \le \E[I_i\nm{X_i}_\infty].
\end{equation}
Set $v_i=\E[I_i\nm{X_i}_\infty^2]$. On the large event
$I_i\nm{X_i}_\infty\le I_i\nm{X_i}_\infty^2/u$. On the small event
$(1-I_i)\nm{\mu_i}_\infty^2\le u(1-I_i)\nm{\mu_i}_\infty$.
Applying \eqref{balance} to the contribution from $I_i=0$ gives
\[
 \E\nm{\mu_i}_\infty\le 2v_i/u,\qquad
 \E\nm{\mu_i}_\infty^2\le v_i+u(v_i/u)=2v_i .
\]
Summing and using the triangle inequality yields
\begin{equation}\label{resid}
 \E\nm{\mu_\circ}_\infty\le 2v/u,\qquad
 \sum_i\E\nm{\mu_i}_\infty^2\le 2v.
\end{equation}

\step{Control variances and widths}
Write $\Gamma_\mu=\Cov(\mu_\circ)$ and $H_0=\E(Q_0-Q)$. Independence of the $\mu_i$
and total covariance give
\begin{equation}\label{covbalance}
 \Sigma=Q_0-H_0+\Gamma_\mu,\qquad
 \max_j (\Gamma_\mu)_{jj}\le2v,\qquad
 \E\max_j(Q_0-Q)_{jj}\le\sum_i u^2\Prb(I_i=1)\le v .
\end{equation}
For the identity in \eqref{covbalance}, use \eqref{condQ} and
$\Sigma=\E\Cov(W\mid\mathcal F)+\Cov(\E[W\mid\mathcal F])=\E Q+\Gamma_\mu$.
Independence gives $(\Gamma_\mu)_{jj}=\sum_i\E(\mu_i)_j^2\le2v$
by \eqref{resid}. For the last bound in \eqref{covbalance}, use
$Q_0-Q=\sum_i I_i C_i$ from \eqref{condQ}, $(C_i)_{jj}\le u^2$, and
$u^2\Prb(I_i=1)\le v_i$. In particular $\max_j(H_0)_{jj}\le v$.
For positive semidefinite $S$ let $G_S\sim N(0,S)$ and
$g_S=\E\nm{G_S}_\infty$. All Gaussian sums in this proof use
independent terms, conditionally on $\mathcal F$ for random matrices.
For $S\preceq T$, write $G_T$ in law as $G_S+G_{T-S}$ with
independent terms. Conditioning on $G_S$ and applying Jensen yields
$g_S\le g_T$. Also $g_T\le g_S+g_{T-S}$ by the triangle inequality.
By \eqref{condQ} and \eqref{covbalance},
$Q\preceq Q_0\preceq\Sigma+H_0$. Scaling the coordinates in
\eqref{width} gives
\begin{equation}\label{Qwidth}
 g_Q\le g_{Q_0}\le g+g_{H_0}\le g+C\sqrt{Lv}\le Cg .
\end{equation}
Zero-variance coordinates can be omitted when applying \eqref{width}.
Let $\mathcal E=\{\max_j(Q_0-Q)_{jj}\le1/4\}$. By
\eqref{covbalance} and Markov's inequality,
\begin{equation}\label{Qevent}
 \Prb(\mathcal E^c)\le4v,\qquad
 \min_j Q_{jj}\ge1-2v-1/4\ge1/2\quad\text{on }\mathcal E .
\end{equation}
Indeed $(Q_0)_{jj}=1+(H_0)_{jj}-(\Gamma_\mu)_{jj}\ge1-2v$.

\step{Compare conditional laws}
On $\mathcal E$ let $D_Q=\diag(Q_{jj}^{-1/2})$. By \eqref{Qevent},
$\max_j(D_Q)_{jj}\le\sqrt2$.
Conditional on $\mathcal F$, the summands $D_Q(X_i-\mu_i)$ have maximum
norm at most $2\sqrt2\,u$, and their sum has covariance $D_Q Q D_Q$ with
unit diagonal. Its Gaussian width is
$\E[\nm{D_Q G_Q}_\infty\mid\mathcal F]\le\sqrt2 g_Q$.
Because $D_Q$ maps rectangles bijectively onto rectangles,
\eqref{target} and \eqref{Qwidth} give
\begin{equation}\label{condclt}
 \dist(\mathcal L(W-\mu_\circ\mid\mathcal F),N(0,Q))\le CguL
 \qquad\text{on }\mathcal E .
\end{equation}

For a fixed $z$ and $\min_j S_{jj}\ge1/2$, a change in rectangle
membership requires the maximum of the signed coordinates minus
their thresholds to lie in $[-\nm z_\infty,\nm z_\infty]$.
Applying \eqref{intrinsic} gives
\begin{equation}\label{translate}
 \dist(G_S,G_S+z)\le Cg_S\nm z_\infty .
\end{equation}
For an independent random shift, condition on the shift and then
average \eqref{translate}. With conditional Gaussian laws given
$\mathcal F$, first use the fixed shift $\mu_\circ$ and then an
independent Gaussian increment $G_{Q_0-Q}$. By \eqref{Qwidth}
and \eqref{Qevent}, on $\mathcal E$,
\begin{equation}\label{twoShifts}
 \dist(\mu_\circ+G_Q,G_Q)\le Cg\nm{\mu_\circ}_\infty,\qquad
 \dist(G_Q,G_{Q_0})\le Cg\,g_{Q_0-Q}.
\end{equation}
By \eqref{width}, Jensen's inequality and \eqref{covbalance},
\begin{equation}\label{shiftmean}
 \E g_{Q_0-Q}\le C\sqrt{L\,\E\max_j(Q_0-Q)_{jj}}\le C\sqrt{Lv}.
\end{equation}

Finally $Q_0+\Gamma_\mu=\Sigma+H_0$ by \eqref{covbalance}, so
$G_{Q_0}+G_{\Gamma_\mu}$ and $Z+G_{H_0}$ have the same law.
Both base covariances have diagonal entries at least $1/2$.
Apply \eqref{translate} twice, then use \eqref{Qwidth} and the
diagonal estimates in \eqref{covbalance} to obtain
\begin{equation}\label{shiftlast}
 \dist(G_{Q_0},Z)\le Cg_{Q_0}g_{\Gamma_\mu}+Cg g_{H_0}\le Cg\sqrt{Lv}.
\end{equation}

\step{Averaging}
For a fixed rectangle $A$, put $P_A=\Prb\{W\in A\mid\mathcal F\}$
and $p_A=\Prb\{Z\in A\}$. On $\mathcal E$ the intermediate laws are
those of $\mu_\circ+G_Q$, $G_Q$ and $G_{Q_0}$ given $\mathcal F$.
Apply \eqref{condclt} to $A-\mu_\circ$, which is fixed given
$\mathcal F$, and use \eqref{twoShifts} and \eqref{shiftlast} at $A$.
The triangle inequality gives
\begin{equation}\label{foursteps}
 |P_A-p_A|
 \le Cg\left(uL+\nm{\mu_\circ}_\infty+g_{Q_0-Q}+\sqrt{Lv}\right).
\end{equation}
On $\mathcal E^c$ use $|P_A-p_A|\le1$. Since
$|\E P_A-p_A|\le\E[\one_{\mathcal E}|P_A-p_A|]+\Prb(\mathcal E^c)$,
we may average \eqref{foursteps} before taking the supremum over $A$.
Using \eqref{resid}, \eqref{shiftmean} and \eqref{Qevent}, we obtain
\[
 \dist(W,Z)\le Cg\left(uL+v/u+\sqrt{Lv}\right)+4v
 \le Cg(uL+v/u).
\]
For the last step, $2\sqrt{Lv}\le uL+v/u$ and $4v\le4v/u$ since
$u\le1$ in the regime under consideration. Enlarging $C$ covers the
other regime. Take the infimum over $u$ and also use $\dist\le1$
to get \eqref{tail}. For $q>2$, $v(u)\le M_q^q u^{2-q}$, and at
$u=M_q L^{-1/q}$,
\[
 uL+\frac{v(u)}u\le M_q L^{1-1/q}+M_q^q u^{1-q}
 =2M_q L^{1-1/q}.
\]
This proves \eqref{moment}.
\end{proof}
\subsection{Relative errors by replication}\label{sec:replication}

\begin{proof}[Proof of Corollary~\ref{cor:relative}]
Fix $A\in\Rect_p$, let $u=\Prb\{Z\notin A\}\ge\alpha$,
$v=\Prb\{W\notin A\}$ and $k=\lfloor1/u\rfloor$.
Following \cite[Lemma~2.1]{CCmd}, concatenate $k$ independent copies
of the entire array. The enlarged rows are independent and still
bounded by $\delta$ in maximum norm. The Gaussian counterpart consists
of independent blocks $Z^{(1)},\ldots,Z^{(k)}$ with law $N(0,\Sigma)$.

\step{Width of the product}
For a sign $s\in\{-1,1\}$ and indices $j\le p$, $l\le k$, compare
$sZ_j^{(l)}$ with $sZ_j+N_l$, where the $N_l$ are independent
standard normals independent of $Z$. Within a block the increment
variances agree. Between blocks the first variance is $2$ and the
second is $2+\E(sZ_j-s'Z_{j'})^2$. By \eqref{sudakov},
\begin{equation}\label{repwidth}
 \E\max_{l\le k}\nm{Z^{(l)}}_\infty
 \le \E\max_{s,j,l}(sZ_j+N_l)
 =g_\Sigma+\E\max_{l\le k}N_l\le g_\Sigma+\sqrt{2\log k}.
\end{equation}
Indeed, for $\theta>0$, Jensen's inequality gives
$\E\max_l N_l\le(\log k)/\theta+\theta/2$.
Minimize in $\theta$ for $k>1$ or let $\theta\downarrow0$ for $k=1$.

\step{From the product to one rectangle}
The probabilities of $A^k$ under the two product laws are
$(1-v)^k$ and $(1-u)^k$. Since $k\le1/\alpha$, applying \eqref{target}
in dimension $kp$ and using \eqref{repwidth} gives
\begin{equation}\label{powererror}
 \big|(1-v)^k-(1-u)^k\big|\le C_1 r_\alpha .
\end{equation}
If $u>1/2$, then $k=1$ and division by $u$ gives
$|v/u-1|\le2C_1 r_\alpha$. For $u\le1/2$, we have
$ku\ge1-u\ge1/2$. Concavity on $[0,1/2]$ gives
$\log(1-u)\ge-2u\log 2$, so
$(1-u)^k\ge(1-u)^{1/u}\ge1/4$.
Choose $c$ so that $C_1c\le1/8$. By \eqref{powererror} both
powers are at least $1/8$. At every $x$ between $u$ and $v$,
$k(1-x)^{k-1}\ge k(1-x)^k\ge k/8$.
The mean value theorem and \eqref{powererror} now give
\[
 |v/u-1|\le\frac{8 C_1 r_\alpha}{ku}\le16 C_1 r_\alpha .
\]
Taking the supremum over $A$ proves \eqref{relrate}.
\end{proof}

\clearpage
\pdfbookmark[1]{References}{references}
\end{document}